\documentclass[11pt]{article}

\usepackage[T1]{fontenc}
\IfFileExists{sfrm1095.pfb}{}{\usepackage{lmodern}}
\usepackage[utf8]{inputenc}
\usepackage[a4paper,
left=2.0cm,
right=2.0cm,
top=2.3cm,
bottom=2.3cm
]{geometry}
\usepackage{microtype}
\usepackage{comment}
\usepackage{needspace}
\renewenvironment{abstract}
{\begin{center}
		\bfseries\normalsize Abstract
	\end{center}
	\quotation
	\normalsize}
{\endquotation}

\usepackage{amsmath,amssymb,amsthm,mathtools,mathrsfs}
\IfFileExists{thmtools.sty}{\usepackage{thmtools}}{}
\IfFileExists{thm-restate.sty}{\usepackage{thm-restate}}{}
\numberwithin{equation}{section}
\allowdisplaybreaks

\usepackage{graphicx}
\usepackage{booktabs}
\usepackage{array,multirow}
\usepackage{float}
\usepackage{subcaption}
\usepackage[export]{adjustbox}
\usepackage{enumitem}
\usepackage{placeins}
\usepackage{sectsty}
\usepackage{tikz}
\usepackage{xcolor}
\usetikzlibrary{shapes.geometric,positioning,calc,matrix}

\usepackage{xcolor}
\usetikzlibrary{shapes.geometric,calc,intersections}

\definecolor{graphblue}{HTML}{344F6C}
\definecolor{graphteal}{HTML}{2B6F68}
\definecolor{graphink}{HTML}{333333}
\definecolor{firstgroup}{HTML}{B4773C}
\definecolor{lastgroup}{HTML}{397D77}

\definecolor{mycitegreen}{HTML}{00A99D}

\usepackage{hyperref}
\hypersetup{
	colorlinks=true,
	linkcolor=blue,
	citecolor=red!85!black,
	urlcolor=mycitegreen,
	pdfborder={0 0 0}
}

\usepackage[noabbrev]{cleveref}

\newif\ifshowchanges
\showchangestrue

\newcommand{\revisioncolour}{%
	\ifshowchanges\color{blue}\fi
}

\DeclareRobustCommand{\revision}[1]{%
	\ifshowchanges
	\ifvmode\leavevmode\fi
	\begingroup\revisioncolour#1\endgroup
	\else
	#1%
	\fi
}

\usepackage{listings}
\definecolor{codebg}{RGB}{248,248,248}
\definecolor{codeframe}{RGB}{220,220,220}
\definecolor{codecomment}{RGB}{0,96,96}
\definecolor{codestring}{RGB}{128,0,0}
\definecolor{codekeyword}{RGB}{40,40,180}

\lstdefinestyle{pythonstyle}{
	language=Python,
	basicstyle=\ttfamily\small,
	numbers=left,
	numberstyle=\scriptsize\color{gray},
	stepnumber=1,
	numbersep=8pt,
	breaklines=true,
	showstringspaces=false,
	columns=fullflexible,
	frame=single,
	rulecolor=\color{codeframe},
	backgroundcolor=\color{codebg},
	keywordstyle=\color{codekeyword},
	commentstyle=\itshape\color{codecomment},
	stringstyle=\color{codestring}
}
\sectionfont{\centering}
\theoremstyle{plain}
\newtheorem{theorem}{Theorem}[section]

\newtheorem{lemma}[theorem]{Lemma}
\newtheorem{proposition}[theorem]{Proposition}

\newtheorem{conjecture}[theorem]{Conjecture}

\newtheorem{claim}[theorem]{Claim}

\theoremstyle{definition}
\newtheorem{definition}[theorem]{Definition}

\newtheorem{question}[theorem]{Question}

\theoremstyle{remark}

\crefname{theorem}{Theorem}{Theorems}
\crefname{lemma}{Lemma}{Lemmas}
\crefname{proposition}{Proposition}{Propositions}
\crefname{corollary}{Corollary}{Corollaries}
\crefname{conjecture}{Conjecture}{Conjectures}
\crefname{problem}{Problem}{Problems}
\crefname{claim}{Claim}{Claims}
\crefname{observation}{Observation}{Observations}
\crefname{fact}{Fact}{Facts}
\crefname{definition}{Definition}{Definitions}
\crefname{construction}{Construction}{Constructions}
\crefname{question}{Question}{Questions}
\crefname{setup}{Setup}{Setups}
\crefname{example}{Example}{Examples}
\crefname{remark}{Remark}{Remarks}
\crefname{section}{Section}{Sections}
\Crefname{section}{Section}{Sections}
\crefname{subsection}{Subsection}{Subsections}
\Crefname{subsection}{Subsection}{Subsections}
\crefname{subsubsection}{Subsubsection}{Subsubsections}
\Crefname{subsubsection}{Subsubsection}{Subsubsections}
\crefrangelabelformat{lemma}{#3#1#4--#5#2#6}

\makeatletter
\newcommand{\labelinthm}[1]{%
	\label{temp#1}%
	\protected@write\@auxout{}{%
		\string\newlabel{#1}{{\emph{\ref{temp#1}}}{\thepage}{\emph{\ref{temp#1}}}{temp#1}{}}%
	}%
}
\makeatother


\usepackage{appendix}

\title{Hamilton Cycles in Strongly Well-Connected Regular Digraphs}

\author{%
	Zhilan Wang\thanks{%
		School of Mathematics, Shandong University, Jinan 250100, China.
		E-mail:
		\href{mailto:zhilanwang@sdu.edu.cn}{\texttt{zhilanwang@sdu.edu.cn}} (Zhilan Wang);
		\href{mailto:zhiminwang98@163.com}{\texttt{zhiminwang98@163.com}} (Zhimin Wang);
        \href{mailto:snwei@mail.sdu.edu.cn}{\texttt{snwei@mail.sdu.edu.cn}} (Shunan Wei);
		\href{mailto:yanj@sdu.edu.cn}{\texttt{yanj@sdu.edu.cn}} (J. Yan).
		The authors were supported by the National Natural Science Foundation of China
		(No. 12571373) and the Shandong Seed Program
		(No. SDZZ-ZR-202602189).}
	\and
	Zhimin Wang\footnotemark[1]
	\and
  Shunan Wei\footnotemark[1]
  \and
	Jin Yan\footnotemark[1]
}

\date{}

\begin{document}
	\maketitle
	\linespread{1.2}
	
	\newcommand{\row}{\operatorname{row}}
	\newcommand{\col}{\operatorname{col}}
		
\begin{abstract}
A digraph is $d$-regular if every vertex has in-degree and out-degree exactly $d$. K\"uhn and Osthus conjectured that every strongly $2$-connected $d$-regular digraph on $n$ vertices with $d\ge n/3$ contains a Hamilton cycle in a survey[European J. Combin.33 (2012), 750-766]. The coefficient $1/3$ is best possible.
Lo, Patel and Y\i ld\i z disproved this conjecture and introduced strong well-connectivity: for every partition $(A,B)$ of $V(D)$ with $|A|,|B|\ge 2$, there exist two vertex-disjoint crossing arcs in opposite directions. They proved that $d\ge(1/3+\varepsilon)n$ suffices for every fixed $\varepsilon>0$, and asked whether $d\ge n/3$ suffices[J. Combin. Theory Ser. B 164 (2024), 119-160]. In this paper, we answer this question affirmatively for all sufficiently large strongly well-connected $d$-regular digraphs.
\end{abstract}	


	
\section{Introduction}
The study of degree conditions for the existence of Hamilton cycles is a fundamental topic in extremal graph theory. A classical theorem of Dirac~\cite{Dirac1952} states that every graph on $n\ge3$ vertices with minimum degree at least $n/2$ contains a Hamilton cycle. This result has inspired numerous extensions involving degree sums and degree sequences. For further background on Hamiltonian graph theory, see the survey by Gould~\cite{Gould2003}. For regular graphs, connectivity can lower the Dirac bound. Jackson~\cite{Jackson1980} proved in 1980 that every $2$-connected $d$-regular graph on $n$ vertices with $d\ge n/3$ contains a Hamilton cycle. In 2016, K\"uhn, Lo, Osthus and Staden~\cite{KLOS2016} showed that every sufficiently large $3$-connected $d$-regular graph on $n$ vertices with $d\ge n/4$ contains a Hamilton cycle. A digraph is \emph{$d$-regular} if every vertex has in-degree and out-degree exactly $d$. K\"uhn and Osthus~\cite{KOSurvey} proposed an analogous conjecture for regular digraphs.	
	
	\begin{conjecture}[\cite{KOSurvey}]\label{conj:KO}
		Every strongly $2$-connected $d$-regular digraph on $n$ vertices with $d\ge n/3$ contains a Hamilton cycle.
	\end{conjecture}
	
Lo, Patel and Y\i ld\i z~\cite{LPY2024} disproved Conjecture~\ref{conj:KO} and introduced \emph{strongly well-connected}, which requires two vertex-disjoint crossing arcs in opposite directions across every partition $(A,B)$ with $|A|,|B|\ge2$ (neither it nor strong $2$-connectivity implies the other). They proved that for every $\varepsilon>0$, every strongly well-connected $d$-regular digraph on $n\ge n_0$ vertices with $d\ge(1/3+\varepsilon)n$ contains a Hamilton cycle. This is an asymptotic directed counterpart of Jackson's theorem. They also asked whether the additive term $\varepsilon n$ can be removed.
	
	\begin{question}[{\cite{LPY2024}}]\label{conj:exact}
		Does every \normalcolor strongly well-connected $d$-regular digraph on $n$ vertices with $d\ge n/3$ contain a Hamilton cycle?
	\end{question}
	
	In this paper, we answer Question~\ref{conj:exact} affirmatively for all sufficiently large digraphs. The coefficient $1/3$ in Theorem~\ref{thm:main} is best possible, see \cite{LPY2024}.
	
	\begin{theorem}\label{thm:main}
		There exists an integer $n_0$ such that every strongly well-connected $d$-regular digraph on $n\ge n_0$ vertices with $d\ge n/3$ contains a Hamilton cycle.
	\end{theorem}
	
For oriented graphs, Keevash, K\"uhn and Osthus~\cite{KKO2009} proved that every sufficiently large oriented graph $D$ on $n$ vertices with $\delta^0(D)\geq\lceil(3n-4)/8\rceil$ contains a Hamilton cycle. Under the additional assumption of regularity, Jackson~\cite{Jackson1981} conjectured that every $d$-regular oriented graph on at most $4d+1$ vertices with $d>2$ contains a Hamilton cycle. Lo, Patel and Y\i ld\i z proved this conjecture asymptotically~\cite{LPY2024} and later for sufficiently large oriented graphs~\cite{LPY2025}. For properties of oriented graphs that are stronger than Hamiltonicity, see \cite{KellyKuhnOsthus2010,WangWangZhang2025,ZhouYan2027}.
	
\paragraph{Proof Strategy.} Our proof reduces the extremal case to a structural statement involving three almost-complete directed rectangles, resting on three ingredients, each targeting a specific obstruction to removing the $\varepsilon n$ slack in the regime $d\ge(1/3+\varepsilon)n$. Strong well-connectivity provides the structural control absent from strong $2$-connectivity, excluding precisely the sparse configurations behind the counterexamples to the K\"uhn-Osthus conjecture. A Hall-type selection of protected witnesses compensates for the loss of the $\varepsilon n$ slack. The three-rectangle structure and its row-column intersection properties then yield a contradiction with $n\le 3d$.
	
The remaining steps follow standard lines. If the digraph is a robust out-expander, a known criterion yields the conclusion.  Otherwise a non-expansion witness gives a $2\times 2$ partition with few exceptional arcs, whose contraction reduces the problem to degrees within $o(n)$ of $n/3$, this is where the $\varepsilon n$ slack is eliminated. We then analyse two auxiliary families (Definition~\ref{def:auxiliary}) encoding the row-column pairings, in the non-extremal case, Hamilton cycles in them lift to Hamilton
	cycles in the original digraph.

\paragraph{Organization.} In Sections~\ref{sec:preliminaries} and~\ref{sec:main-proof}, we introduce the notation and preliminaries, develop the auxiliary digraph framework, settle the non-extremal case, and reduce the extremal case to the structural statement in Theorem~\ref{thm:partial} concerning three dense rectangles. Assuming Theorem~\ref{thm:partial}, we then prove Theorem~\ref{thm:main}. Section~\ref{sec:recttools} is devoted to the proof of Theorem~\ref{thm:partial}. Finally,  Section~\ref{sec:concluding} discusses an open problem.

\section{Preliminaries}\label{sec:preliminaries}
	
Throughout, digraphs are finite, have no loops or parallel arcs, and may contain both arcs between a pair of distinct vertices.
For a digraph $D$, write $V(D)$ for its vertex set, $E(D)$ for its arc set, $|D|=|V(D)|$, and $e(D)=|E(D)|$.
For $S \subseteq V(D)$, let $D[S]$ be the subdigraph induced by $S$ and let $D-S=D[V(D)\setminus S]$.
For $A,B\subseteq V(D)$, not necessarily disjoint, put $E_D(A,B)=\{ab\in E(D): a\in A,\ b\in B\}$ and $e_D(A,B)=|E_D(A,B)|$. We omit the subscript $D$ when there is no ambiguity. The notation $D[A,B]$ denotes the digraph with vertex set $A\cup B$ and arc set $E_D(A,B)$.
A \emph{directed path} $P$ of length $k$ is a sequence of distinct vertices $v_0,\ldots,v_k$ with $v_{i-1}v_i\in E(D)$ for $1\le i\le k$.
A \emph{path system} in $D$ is a set of pairwise vertex-disjoint directed paths. For a path system $Q$, write $E(Q)$ for the union of its arc sets and $e(Q)=|E(Q)|$. For a graph $G$, let $\Delta(G)$ and $\delta(G)$ denote its maximum and minimum degree. For a digraph $D$ and $v\in V(D)$, let $N_D^+(v)$ and $N_D^-(v)$ denote the out- and in-neighbours of $v$, and $d_D^\pm(v)=|N_D^\pm(v)|$ the corresponding degrees.
For $S \subseteq V(D)$, write $d_S^\pm(v)=d_D^\pm(v,S)=|N_D^\pm(v)\cap S|$. Let $\delta^+(D)$ and $\delta^-(D)$ be the \emph{minimum out-} and \emph{in-degree} of $D$, and $\delta^0(D) := \min\{\delta^+(D), \delta^-(D)\}$ be the \emph{minimum semi-degree}.
Similarly, the \emph{maximum semi-degree} $\Delta^0(D)$ of $D$ is defined by $\Delta^0(D) := \max\{\Delta^+(D), \Delta^-(D)\}$ where $\Delta^+(D)$ and $\Delta^-(D)$ denote the \emph{maximum out-} and \emph{in-degree} of $D$ respectively.
	
All paths and cycles in a digraph are directed, and disjoint means vertex-disjoint unless stated otherwise. For a positive integer $t$, let $[t]=\{1,\ldots,t\}$. Floors and ceilings are omitted when they are not needed. In a hierarchy $0<\alpha\ll\beta\ll\gamma$ the constants are chosen from right to left, each sufficiently small in terms of the constants to its right.

We relate the absence of a sparse pair of large vertex sets to robust expansion.
	
	\begin{definition}\label{def:robust}
		For a digraph $F$ of order $r$, a set $S\subseteq V(F)$ and $0<\nu\le\tau<1$, put $\mathbb{RN}^+_{\nu,F}(S)=\{v\in V(F):|N_F^-(v)\cap S|\ge\nu r\}$. The digraph $F$ is a \emph{robust $(\nu,\tau)$-out-expander} if $|\mathbb{RN}^+_{\nu,F}(S)|\ge|S|+\nu r$ whenever $\tau r\le|S|\le(1-\tau)r$.
	\end{definition}
	
	We use the following criterion for robust out-expanders.
	
	\begin{lemma}[\cite{KOT2010,LoPatel2018}]\label{thm:robustHam}
		Let $1/r\ll\nu\le\tau\ll\gamma<1$. Every robust $(\nu,\tau)$-out-expander $F$ on $r$ vertices with $\delta^0(F)\ge\gamma r$ contains a Hamilton cycle.
	\end{lemma}
	
	\begin{definition}[$\varepsilon^\prime$-stable digraph]\label{def:stable}
		Let $T$ be a digraph of order $t$. If there are no two (not necessarily disjoint) vertex sets $U_1$ and $U_2$ in $T$ with $|U_i|\geq(1/2-\varepsilon^\prime)t$ for every $i\in[2]$ such that $e(U_1, U_2)\leq(\varepsilon^\prime t)^2$, then we say $T$ is \emph{$\varepsilon^\prime$-stable.}
	\end{definition}
	
	\begin{definition}[Good partition~\cite{LPY2024}]\label{lem:good partition}
		Let $0<\nu\le\tau<1$, and let $D$ be an $n$-vertex digraph.
		Let $\mathcal P=\{V_{ij}:i,j\in[2]\}$ be a partition of $V(D)$ in which the cells may be empty.
		We call the partition $\mathcal{P}$ \emph{$(\nu,\tau)$-good} if the following properties hold
		\begin{enumerate}[label=$(\roman*)$]
			\item\label{pro1} $|V_{i*}|,|V_{*j}|\ge \tau n$ for all $i,j\in[2]$;
			\item\label{pro2} $\sum_{i\neq j}e(V_{i*},V_{*j})\le4\nu n^2$.
		\end{enumerate}
	\end{definition}
	The rows and columns are $V_{i*}=V_{i1}\cup V_{i2}$ and $V_{*i}=V_{1i}\cup V_{2i}$, respectively. An arc from $V_{i*}$ to $V_{*j}$ is \emph{bad} if $i\ne j$, and \emph{good} otherwise. Write $b(D,\mathcal P)$ for the total number of bad arcs and $d_{D,\mathrm{good}}^\pm(v)$ for the out- and in-degrees of $v$ in the subdigraph of good arcs.
	We call $\mathcal P$ \emph{balanced}, independently of whether it is good, if $|V_{12}|=|V_{21}|$, or equivalently, if $|V_{i*}|=|V_{*i}|$ for both $i\in[2]$.
	
	\begin{lemma}[\cite{LPY2024}]\label{lem:goodpartition}
		Let $1/n \ll \nu \ll \tau \ll \alpha<1/2$, and $D$ be an $n$-vertex digraph such that $e(D)\geq(\alpha-\nu)n^2$ and $\Delta^0(D)\leq \alpha n$. If $D$ is not a robust $(\nu,\tau)$-out-expander, then $D$ admits a $(\nu,\tau)$-good partition.
	\end{lemma}
	
	Let $\mathcal{Q}$ be a path system in $D$, and regard every vertex not covered by $\mathcal{Q}$ as a one-vertex path. These paths partition $V(D)$. We refer to them as \emph{items}. For an item $P$, we retain its underlying path together with its \emph{initial vertex} $\operatorname{first}(P)$ and \emph{terminal vertex} $\operatorname{last}(P)$. The \emph{contracted digraph} $D/\mathcal{Q}$ has the items as its vertex set, and its arc set is defined by
	\begin{equation}\label{eq:contractionrule}
		PQ\in E(D/\mathcal{Q})
		\quad\Longleftrightarrow\quad
		P\ne Q\ \text{ and }\ \operatorname{last}(P)\operatorname{first}(Q)\in E(D).
	\end{equation}
	The row coordinate of an item $P$ is inherited from $\operatorname{last}(P)$, and its column coordinate from $\operatorname{first}(P)$. Thus an item whose underlying path starts in $V_{ij}$ and ends in $V_{i'j'}$ is placed in $V'_{i'j}$. Loops are deleted.

	\section{Proof of the Main Theorem}\label{sec:main-proof}
	This section proves Theorem~\ref{thm:main}. We first present some lemmas in Section~\ref{sec:constants}, then introduce two auxiliary digraphs and prove the non-extremal case in Section~\ref{sec:auxiliary-lifting}, and finally preprocess the extremal case and, using Theorem~\ref{thm:partial} in Section~\ref{sec:3.4}, complete the proof. The proof of Theorem~\ref{thm:partial} is lengthy and is therefore deferred to Section~\ref{sec:recttools}.
	
	\subsection{Preliminary Lemma}\label{sec:constants}
	We first state the directed analogue of Dirac's theorem, established by Ghouila-Houri.
	\begin{theorem}[Ghouila-Houri, \cite{GhouilaHouri1960}]\label{thm:ghouila-houri}
		Let $D$ be a strongly connected digraph of order $n\ge2$. If $d_D^+(v)+d_D^-(v)\ge n$ for every $v\in V(D)$, then $D$ contains a Hamilton cycle.
	\end{theorem}
	
	Let $D_0$ be the given strongly well-connected $d$-regular digraph on $n$ vertices. Choose the constants in the order
	\[
	0<1/n\ll\nu\ll\lambda\ll\upsilon\ll\varsigma\ll\varepsilon'\ll\varepsilon_1\ll\varepsilon\ll\tau\ll1/5,
	\]
	and in addition choose $\nu\ll\lambda^2$ and $n$ sufficiently large so that all inequalities below hold. By Theorem~\ref{thm:ghouila-houri}, assume that $n/3\le d<n/2$. In this subsection, we construct a balanced $(2\nu,\tau)$-good partition with nonempty off-diagonal classes by contracting a small path system of bad arcs.
	
	If $D_0$ is a robust $(\nu,\tau)$-out-expander, then Lemma~\ref{thm:robustHam} yields a Hamilton cycle. Hence we may assume that $D_0$ is not a robust $(\nu,\tau)$-out-expander. Applying Lemma~\ref{lem:goodpartition} with $\alpha=d/n$ then gives a good partition of $V(D_0)$. Among all good partitions, choose $\mathcal P_0=\{V_{11},V_{12},V_{21},V_{22}\}$ with the fewest bad arcs, and denote their number by $b$. Thus $b\le4\nu n^2$. Put $V_{i*}=V_{i1}\cup V_{i2}$ and $V_{*i}=V_{1i}\cup V_{2i}$ for $i\in[2]$. The choice yields two immediate propositions. Since every row and column has at least $\tau n$ vertices, counting the bad arcs leaving $V_{i*}$ and entering $V_{*i}$ gives $|V_{*i}|,|V_{i*}|\ge d-4\nu n/\tau\ge n/4$. Using these improved lower bounds in the same counts yields $|V_{i*}|,|V_{*i}|\ge d-16\nu n$. Applying the latter inequality to the other row or column also gives $|V_{i*}|,|V_{*i}|\le n-d+16\nu n$. On the other hand, if a vertex $v$ had more than $d/2$ bad out-neighbours, then moving it to the other row while keeping its column fixed would decrease $b$, since this change keeps every row and column of size at least $\tau n$ and keeps the number of bad arcs at most $4\nu n^2$, contrary to the minimality of $\mathcal P_0$. The analogous incoming bound follows by moving a vertex between columns. These facts give the following proposition.
	
\begin{proposition}\label{prop:optimal-partition}
The following statements hold.

$(i)$  Every row and column satisfies $d-16\nu n\le|V_{i*}|,|V_{*i}|\le n-d+16\nu n$.
		
$(ii)$ Every vertex has at most $d/2$ bad out-neighbours and at most $d/2$ bad in-neighbours.
\end{proposition}
	For $i\ne j$, let $F_{ij}$ be the spanning subdigraph of $D_0$ with arc set $E_{D_0}(V_{i*},V_{*j})$. Counting out-degrees over $V_{1*}$ and in-degrees over $V_{*2}$ gives
	\begin{equation}\label{eq:imbalance}
		d(|V_{12}|-|V_{21}|)=e(F_{12})-e(F_{21}).
	\end{equation}
	Combined with $e(F_{12}),e(F_{21})\le b$ and Proposition~\ref{prop:optimal-partition}(ii), this gives $||V_{12}|-|V_{21}||\le b/d\le12\nu n$ and $\Delta^0(F_{12}),\Delta^0(F_{21})\le d/2$. Before constructing the balanced partition, we present two lemmas: the two-row, two-column case of \cite[Lemma~4.10]{LPY2024}, and one for selecting a path system of bad arcs.
	
	\begin{lemma}[\cite{LPY2024}]\label{lem:balanceidentity}
		Let $\mathcal{P}=\{V_{ij} : i,j \in [2]\}$ be a good partition for a digraph $D$ and let $\mathcal{Q}$ be a path system consisting of bad arcs.
		If $|E(\mathcal{Q}) \cap E(V_{1*}, V_{*2})| -|E(\mathcal{Q}) \cap E(V_{2*}, V_{*1})| =|V_{12}| - |V_{21}|$, then the partition $\mathcal P'$ obtained by contracting $\mathcal{Q}$ with respect to $\mathcal P$ is balanced.
	\end{lemma}
	\begin{lemma}[\cite{LPY2024}]\label{lem:path system}
		Let $0 < \gamma \ll \alpha < 1$ be constants, and let $D$ be a digraph on $n$ vertices.
		Let $D_1, D_2$ be pairwise arc-disjoint subdigraphs of $D$ with $\sum_{i \in [2]} e(D_i) \leq \gamma n^2\ \text{and}\
		\Delta^0(D_i) \leq \alpha n\ \text{for each}\ i \in [2].$
		Then, there are path system $Q_i$ in $D_i$ for $i\in[2]$ such that $\bigcup_{i \in [2]} Q_i$ is cycle-free and $e(Q_i) \geq \left\lfloor \frac{e(D_i)}{\alpha n} \right\rfloor$ for all $i \in [2]$.
	\end{lemma}
	We now contract a small path system of bad arcs to balance the partition.
	\begin{lemma}\label{lem:balancing}
		There is a path system $Q$ consisting of bad arcs, with $q=e(Q)\le 12\nu n+2$, such that contracting $Q$ yields a balanced $(2\nu,\tau)$-good partition with $|V_{12}'|=|V_{21}'|\neq 0$, where $V_{12}'$ and $V_{21}'$ denote the two off-diagonal cells of the contracted partition.
	\end{lemma}
	\begin{proof}
		By interchanging the two indices if necessary, we may assume that $h=|V_{12}|-|V_{21}|\ge0$. By \eqref{eq:imbalance}, $e(F_{12})\ge dh$. To use a fixed degree parameter, add $3d-n$ isolated vertices to $F_{12}$. Applying Lemma~\ref{lem:path system} to $F_{12}$ and the empty digraph, with $\alpha=1/6$ and $\gamma=4\nu$, yields a directed linear forest with at least $\lfloor e(F_{12})/(d/2)\rfloor\ge 2h$ arcs. Indeed, $e(F_{12})\le4\nu n^2\le4\nu(3d)^2$ and $\Delta^0(F_{12})\le d/2=\alpha(3d)$. All selected arcs belong to the original $F_{12}$.
		
		Suppose first that $V_{12},V_{21}\neq\emptyset$. If $h=0$, take $Q=\emptyset$. Otherwise, retain exactly $h$ arcs of the forest. These arcs form a path system all of whose arcs go from $V_{1*}$ to $V_{*2}$. By Lemma~\ref{lem:balanceidentity}, its contraction is balanced. Moreover, no vertex of $V_{21}$ belongs to $F_{12}$, so the second off-diagonal class remains nonempty after the contraction. By balance, the first is nonempty as well.
		If $V_{12}=V_{21}=\emptyset$, then the two diagonal classes partition $V(D_0)$, and each has at least two vertices. By strong well-connectivity, there are two disjoint arcs, one from $V_{11}$ to $V_{22}$ and the other from $V_{22}$ to $V_{11}$. Contracting these two arcs creates a vertex in each of the two off-diagonal classes and preserves balance.
		
		It remains to consider the case $V_{21}=\emptyset$ with $r:=|V_{12}|>0$. Suppose first that $r\ge2$. Choose a sub-path-system $Q_0$ with exactly $2r$ arcs and no isolated vertices, and write $A=V_{11}$, $X=V_{12}$, $B=V_{22}$. Since the path system $Q$ consists of bad arcs and every arc of $Q_0$ has its tail in $A\cup X$ and its head in $X\cup B$, every nontrivial component $P$ of $Q_0$ satisfies $e(P)\le |V(P)\cap X|+1$ if $P$ is an $A$-$B$-path, and $e(P)\le |V(P)\cap X|$ otherwise. Let $p$ be the number of $A$-$B$-paths in $Q_0$. Since the components of $Q_0$ are vertex-disjoint, $2r=e(Q_0)\le |X|+p=r+p$, hence $p\ge r$. As $r\ge2$, at least one of these paths contains at most $r$ arcs; otherwise each would contain at least $r$ vertices of $X$, contradicting their vertex-disjointness. Keep an $A$-$B$-path with at most $r$ arcs and enough additional arcs of $Q_0$ to obtain a sub-path-system $Q$ with exactly $r$ arcs (this holds true because all the arcs in $F_{12}$ are bad arcs and $|E(Q_0)|=2r$). The retained $A$-$B$-path contracts to a vertex of the new $V_{21}'$, while Lemma~\ref{lem:balanceidentity} gives balance and hence a nonempty new $V_{12}'$.
		Finally, suppose that $V_{21}=\emptyset$ and $V_{12}=\{x\}$. Put $A=V_{11}$ and $B=V_{22}$. If there is no arc from $A$ to $B$, then the bad in-degree and out-degree bounds at $x$ (Proposition~\ref{prop:optimal-partition}(ii)) give $e(F_{12})=d_A^-(x)+d_B^+(x)\le d$. By \eqref{eq:imbalance}, there is $e(F_{12})-e(F_{21})=d$. Then we have $e(F_{21})=0$, so there is also no arc from $B$ to $A$. Hence every arc crossing the cut $(A,B\cup\{x\})$ is incident with $x$, which contradicts strong well-connectivity. Thus there is an arc from $A$ to $B$. Contracting this arc creates a vertex in the new $V_{21}'$, while $x$ remains in the new $V_{12}'$.
		
		Except when both off-diagonal classes are empty, we have $q=h$. In that exceptional case, $q=2$. Since $h=||V_{12}|-|V_{21}||\le12\nu n$, the asserted bound $q\le12\nu n+2$ follows. By Proposition~\ref{prop:optimal-partition}(i) and Lemma~\ref{lem:contraction} below, each new row and column has size at least $d-16\nu n-q\ge\tau(n-q)$, and the number of bad arcs is at most $4\nu n^2\le8\nu(n-q)^2$. Thus the contracted partition is $(2\nu,\tau)$-good.
	\end{proof}
	We fix once and for all a path system $Q$ as given by Lemma~\ref{lem:balancing} and set $D:=D_0/Q$, $N:=|D|=n-q$. Let $\mathcal P=\{V_{11},V_{12},V_{21},V_{22}\}$ be the balanced partition of $D$. By Lemma~\ref{lem:balancing}, $|V_{12}|=|V_{21}|=:k>0$ and $\mathcal P$ is $(2\nu,\tau)$-good. Lemma~\ref{lem:contraction} below and Proposition~\ref{prop:optimal-partition} give the following proposition.
	
\begin{proposition}\label{prop:contracted-estimates}
		The following conculsions hold.

$(i)$ $b(D,\mathcal P)\le4\nu n^2$ and $|V_{i*}|,|V_{*i}|\ge d-16\nu n-q$ for $i\in[2]$.

$(ii)$ Every vertex $v\in V(D)$ satisfies $d-q\le d_D^\pm(v)\le d$ and $d_{D,\mathrm{good}}^\pm(v)\ge d/2-q$.
\end{proposition}
	
	For completeness, define the contraction deficits $f^\pm(v)=d-d_D^\pm(v)$, Proposition~\ref{prop:contracted-estimates}(ii) gives $0\le f^\pm(v)\le q$. For $i\in[2]$, counting the arcs leaving $V_{i*}$ and entering $V_{*i}$ gives $d(|V_{i*}|-|V_{*i}|)=e_D(V_{i*},V_{*(3-i)})-e_D(V_{(3-i)*},V_{*i})+\sum_{v\in V_{i*}}f^+(v)-\sum_{v\in V_{*i}}f^-(v)$.
	We shall use regularity and strong well-connectivity only in $D_0$, not in the contracted digraph $D$.
	
	\subsection{Hamilton Cycles in the Non-Extremal Case}\label{sec:auxiliary-lifting}
	In this section, we pass from the balanced partition $\mathcal P$ of $D$ to two auxiliary digraphs $H_1,H_2$. We treat the non-extremal case, in which $H_1,H_2$ is stable, and show that in this case $D_0$ has a Hamilton cycle.
	
	\begin{definition}[Auxiliary digraphs]\label{def:auxiliary}
		Write $V_{12}=\{x_1,\ldots,x_k\}$ and $V_{21}=\{y_1,\ldots,y_k\}$.
		For $i\in[2]$, the $i^{th}$ layer consists of the good arcs from $V_{i*}$ to $V_{*i}$. Let $\rho$ be a permutation of $[k]$. For $i\in[2]$, define $H_i(\rho)$ on the vertex set $V_{ii}\cup[k]$, where the formal labels in $[k]$ are disjoint from $V(D)$. The source and target maps $s_i,t_i$ send each $v\in V_{ii}$ to $v$ in both roles. On the labels, $s_1(j)=x_j, t_1(j)=y_{\rho(j)},
		s_2(j)=y_{\rho(j)} \mbox{and} t_2(j)=x_j$ for each $j\in[k]$. For distinct $u,v\in V(H_i(\rho))$, put the arc $uv$ in $H_i(\rho)$
		exactly when $s_i(u)t_i(v)$ is an arc of $D$.
	\end{definition}
	Write $H_1=H_1(\mathrm{id})$, and for $i\in[2]$ write $m_i=|H_i(\rho)|$. Note that $m_1$ and $m_2$ do not depend on $\rho$.
	The balanced partition gives $m_i=|V_{i*}|=|V_{*i}|$ for $i\in[2]$ and $m_1+m_2=N$. The maps $s_i$ and $t_i$ are bijections onto $V_{i*}$ and $V_{*i}$, respectively, so the degree in $H_i(\rho)$ differs from the corresponding good degree in $D$ only by the possible deletion of a loop. Hence for each $i\in[2]$ and every permutation $\rho$, $d/2-q-1\le\delta^0(H_i(\rho))\le\Delta^0(H_i(\rho))\le d$.
	
	Relative to the original partition of $D_0$, let $Z_0$ be the set of vertices with bad out-degree or bad in-degree greater than $\lambda n$. There are at most $4\nu n^2$ bad arcs. Each contributes one incidence at its tail and one at its head, so $|Z_0|\le8\nu n/\lambda$. Mark an item of $D$ if its first or last original vertex belongs to $Z_0$. For $i\in[2]$, mark a vertex $u\in V(H_i(\rho))$ if either $s_i(u)$ or $t_i(u)$ is a marked item of $D$, and let $Z_i(\rho)$ be the set of marked auxiliary vertices. The paths of $D_0$ represented by the vertices of $D_0$ are pairwise disjoint. In a fixed layer, an item occurring both as a source and as a target belongs to $V_{ii}$ and represents the same auxiliary vertex in both roles. Thus $|Z_i(\rho)|\le|Z_0|$, and every unmarked vertex of $H_i(\rho)$ has in-degree and out-degree both at least $d-\lambda n-q-1$. These bounds give three uniform estimates, recorded in Proposition~\ref{prop:aux-estimates}. The bound $m_i\ge n/3-28\nu n-2>n/4$ follows from Proposition~\ref{prop:contracted-estimates}(i) and $q\le12\nu n+2$. Thus $|Z_i(\rho)|\le|Z_0|\le 8\nu n/\lambda\le(32\nu/\lambda)m_i$. Moreover, $m_i=N-m_{3-i}\le n-d+16\nu n\le2d+16\nu n$, so $d/2-q-1\ge m_i/5$ for sufficiently large $n$. This yields $\delta^0(H_i(\rho))\ge m_i/5$. Finally, $d-m_i/2\ge(3d-n)/2-8\nu n\ge-8\nu n$ gives $d-\lambda n-q-1\ge(1/2-5\lambda)m_i$, hence $d_{H_i(\rho)}^\pm(v)\ge(1/2-5\lambda)m_i$ for every unmarked vertex $v$. All bounds hold uniformly over $i\in[2]$ and all permutations $\rho$.
	
	\begin{proposition}\label{prop:aux-estimates}
		There is an integer $n_0$ such that for every $n\ge n_0$, every $i\in[2]$ and every permutation $\rho$ of $[k]$, the digraph $H_i(\rho)$ satisfies $m_i\ge n/4, \delta^0(H_i(\rho))\ge m_i/5, |Z_i(\rho)|\le\frac{32\nu}{\lambda}m_i$ and, for every $v\notin Z_i(\rho)$, $d_{H_i(\rho)}^\pm(v)\ge(1/2-5\lambda)m_i$.
	\end{proposition}
	
	We next establish the contraction estimates that will be needed below, which allow a spanning cycle factor of $H_1$ meeting $[k]$ on every cycle, together with a Hamilton cycle of $H_2(\sigma)$ to be converted into a Hamilton cycle of $D_0$.
	
	\begin{lemma}\label{lem:contraction}
		Let $Q$ be a path system in $D$, put $q=e(Q)$, and let $D'=D/Q$. Then $|D'|=|D|-q$. For every item $P\in\mathcal{Q}$, $d_D^+(\operatorname{last}(P))-q\le d_{D'}^+(P)\le d_D^+(\operatorname{last}(P))$ and $d_D^-(\operatorname{first}(P))-q\le d_{D'}^-(P)\le d_D^-(\operatorname{first}(P))$. For a row-column partition $\mathcal P$ of $D$ and its induced partition $\mathcal P'$ of $D'$, the same bounds hold for the good directional degrees. Moreover, the number of bad arcs does not increase, and each row and column loses at most $q$ vertices. Every Hamilton cycle of $D'$ lifts to a Hamilton cycle of $D$.
	\end{lemma}
	\begin{proof}
		A path with $\ell$ arcs reduces the order by $\ell$, giving $|D'|=|D|-q$. Fix an item $P$ and put $x=\operatorname{last}(P)$. Let $A$ be the set of initial vertices of all items other than $P$. Then $A\subseteq V(D)\setminus\{x\}$ and $|A|=|D|-q-1$. By \eqref{eq:contractionrule}, $d^+_{D'}(P)=|N_D^+(x)\cap A|$. Exactly $q$ vertices of $V(D)\setminus\{x\}$ lie outside $A$. Since $D$ is loopless, it follows that $d_D^+(x)-q\le d^+_{D'}(P)\le d_D^+(x)$. Reversing all arcs gives the in-degree bounds. Each retained arc has the row of its original tail and the column of its original head. The bounds therefore hold for good degrees, and distinct surviving bad arcs come from distinct original bad arcs. The endpoint count shows that each row and column loses at most $q$ vertices. Finally, by \eqref{eq:contractionrule}, expanding each item of a Hamilton cycle of $D'$ along its underlying path yields a Hamilton cycle of $D$.
	\end{proof}
	
	The following lemma links stability to the robust out-expander property and will be used to construct Hamilton cycles in $H_1$ and $H_2$.
	\begin{lemma}\label{lem:stable}
		Let $0<1/t\ll \xi,\zeta\ll\upsilon\ll\varsigma\ll\varepsilon'\ll\alpha<1/2$.
		Suppose that $T$ has order $t$, $\delta^0(T)\ge\alpha t$, and a set $Z\subseteq V(T)$ with $|Z|\le\zeta t$ such that $d_T^\pm(v)\ge(1/2-\xi)t$ for every $v\in V(T)\setminus Z$. If $T$ is $\varepsilon'$-stable, then it is a robust $(\upsilon,\varsigma)$-out-expander.
	\end{lemma}
	
	\begin{proof}
		By the hierarchy, we may assume that $\varsigma<\alpha/4,\  \upsilon/\varsigma+\upsilon<\alpha/2,\  \zeta+\upsilon\le\varsigma,\  \xi+2(\zeta+\upsilon)/\alpha+\upsilon<\varepsilon',\  \xi+2\upsilon<\varepsilon'$ and $\upsilon<\varepsilon'^2$.
		Fix $S\subseteq V(T)$ with $\varsigma t\le s:=|S|\le(1-\varsigma)t$ and put
		$R=\mathbb{RN}^+_{\upsilon,T}(S)$, so that $d_T^-(v,S)<\upsilon t$ for every $v\notin R$.
		Then $e_T(S,V(T))\le|R|s+\upsilon t^2$. If $s\le\alpha t/2$, then $\delta^+(T)\ge\alpha t$ yields $e_T(S,V(T))\ge\alpha t s$. We have $|R|\ge\alpha t-(\upsilon t^2)/s \ge(\alpha-\upsilon/\varsigma)t\ge s+\upsilon t$.
		If $\alpha t/2<s\le(1/2-\varepsilon')t$, at least $s-\zeta t$ vertices in $S$ have out-degree at least $(1/2-\xi)t$.
		Therefore $e_T(S,V(T))\ge\bigl((1/2-\xi)t\bigr)(s-\zeta t)$.
		Then we have $|R|\ge (1/2-\xi)t(1-(\zeta t)/s)-\upsilon t^2/s \ge(1/2-\xi-2(\zeta+\upsilon)/\alpha)t\ge s+\upsilon t.$
		If $s\ge(1/2+\xi+\upsilon)t$, every vertex outside $Z$ has at least $s-(1/2+\xi)t\ge\upsilon t$ in-neighbours in $S$. Therefore $|R|\ge(1-\zeta)t\ge s+\upsilon t$.
		It remains that $(1/2-\varepsilon')t<s<(1/2+\xi+\upsilon)t$. Suppose $|R|<s+\upsilon t$. Then $|V(T)\setminus R|>(1/2-\xi-2\upsilon)t\ge(1/2-\varepsilon')t.$ Stability applied to $S,V(T)\setminus R$ gives $e_T(S,V(T)\setminus R)>\varepsilon'^2t^2$. But every vertex outside $R$ has fewer than $\upsilon t$ in-neighbours in $S$, so this arc count is less than $\upsilon t^2$, contradicting $\upsilon<\varepsilon'^2$. The required expansion holds for every allowed $S$.
	\end{proof}
	We now present the key lemma for the non-extremal case.
	\begin{lemma}\label{lem:nonextremal}
		Suppose that $H_1(\mathrm{id})$ is $\varepsilon'$-stable and has a Hamilton cycle $C_1$ whose label-successor permutation is $\sigma_1$. If $H_2(\sigma_1)$ is also $\varepsilon'$-stable, then $D_0$ contains a Hamilton cycle.
	\end{lemma}
	\begin{proof}
		By Proposition~\ref{prop:aux-estimates} and Lemma~\ref{lem:stable}, every $\varepsilon'$-stable auxiliary digraph $H_i(\rho)$ is a robust $(\upsilon,\varsigma)$-out-expander. Since $\delta^0(H_i(\rho))\ge m_i/5$, Lemma~\ref{thm:robustHam} guarantees a Hamilton cycle in each such digraph. In particular, $H_2(\sigma_1)$ has a Hamilton cycle $C_2$. Recall that $D$ admits a balanced four-part partition with $V_{12}=\{x_1,\ldots,x_k\}$, $V_{21}=\{y_1,\ldots,y_k\}$ and $k>0$. Cutting $C_1$ at its labels, the segment from $i$ to $\sigma_1(i)$ lifts to a path $Q_{1,i}:x_i\leadsto y_{\sigma_1(i)}$ in the first layer, by the source and target maps. When $k=1$, take the full cycle as the segment, whose lift has distinct endpoints $x_i$ and $y_i$. The starting vertices $x_i$ are all distinct, as are the ending vertices $y_{\sigma_1(i)}$, and the two classes are disjoint. The lifted paths are therefore vertex-disjoint, and their interiors partition $V_{11}$.
		
		Let $\pi(i)$ be the next label after $i$ on $C_2$. The permutation $\pi$ is cyclic on $[k]$, with the identity allowed when $k=1$. Cutting $C_2$ at the labels, taking the full cycle when $k=1$, gives paths $Q_{2,i}:y_{\sigma_1(i)}\leadsto x_{\pi(i)}$ in the second layer, whose interiors partition $V_{22}$. For each $i$, concatenate $Q_{1,i}$ and $Q_{2,i}$ at $y_{\sigma_1(i)}$. This joins $x_i$ to $x_{\pi(i)}$, with these two endpoints coinciding only when $k=1$. Because $\pi$ is cyclic, these concatenations form a single cycle covering all four classes of $D$. Lemma~\ref{lem:contraction} then expands the original paths of $\mathcal Q$ and produces a Hamilton cycle of $D_0$.
	\end{proof}

	\subsection{Structure of the auxiliary digraph in Extremal Case}
	In this section we treat the extremal case, in which at least one of $H_1,H_2$ is not stable; we first reduce it to $H_1$ being non-stable. If only $H_2(\sigma_1)$ is non-stable, interchanging rows and columns simultaneously in the partitions of $D$ and $D_0$, and enumerating the new off-diagonal classes of $D$ as $x'_i=y_{\sigma_1(i)}$ and $y'_i=x_i$, makes the new $H_1(\mathrm{id})$ equal to the old $H_2(\sigma_1)$, with identical source and target items at every auxiliary vertex. This preserves the good/bad status of each arc, the balanced partition and all estimates above, so we may henceforth assume $H_1=H_1(\mathrm{id})$ is non-stable. A structural analysis (Lemma~\ref{lem:structure}) then shows that $H_1$ falls into one of three cases.
	
	\begin{definition}[Extremal Case $1$ with parameter $\varepsilon$ ]\label{def:EC1}
		A digraph $H$ of order $m$ is said to belong to $\mathbf{EC}1(\varepsilon)$ if it has a partition $V(H)=A\cup B\cup R$ such that $|A|,|B|\ge(1/2-\varepsilon)m$, $|R|\le\varepsilon m$, and, for each $X\in\{A,B\}$ and every $v\in X$, the inequalities $d_{H[X]}^{\pm}(v)\ge |X|-\varepsilon m$ and $e_H(A,B)\le\varepsilon^{2}m^{2}$ hold.
	\end{definition}
	
	\begin{definition}[Extremal Case $2$ with parameter $\varepsilon$]\label{def:EC2}
		A digraph $H$ of order $m$ is said to belong to $\mathbf{EC}2(\varepsilon)$ if it has a partition $V(H)=A\cup B\cup R$ such that $|A|,|B|\ge(1/2-\varepsilon)m$, $|R|\le\varepsilon m$, and the following conditions hold: $|N^{+}(a)\cap B|,|N^{-}(a)\cap B|\ge|B|-\varepsilon m$ for every $a\in A$; $|N^{+}(b)\cap A|,|N^{-}(b)\cap A|\ge|A|-\varepsilon m$ for every $b\in B$; and $e_H(A,A)\le\varepsilon^{2}m^{2}$.
	\end{definition}
	
	\begin{definition}[Extremal Case $3$ with parameters $\varepsilon$ and $\varepsilon_1$]\label{def:EC3}
		A digraph $H$ of order $m$ is said to belong to $\mathbf{EC}3(\varepsilon,\varepsilon_1)$ if it has a partition $V(H)=A_1\cup A_2\cup A_3\cup A_4\cup R$ such that $|R|\le\varepsilon m$, $\varepsilon_1 m/2\le|A_i|\le(1/2-\varepsilon_1 /2)m$ for every $i\in[4]$, and $\bigl||A_1|-|A_3|\bigr|,\bigl||A_2|-|A_4|\bigr|\le\varepsilon m$. Let $\mathcal I=\{(1,1),(3,3),(2,4),(4,2),(1,2),(2,3),(3,4),(4,1)\}$. For every $(i,j)\in\mathcal I$, we have $|N^{+}(v)\cap A_j|\ge(1-\varepsilon)|A_j|$ for each $v\in A_i$, $|N^{-}(w)\cap A_i|\ge(1-\varepsilon)|A_i|$ for each $w\in A_j$, and $e_H(A_1\cup A_4,A_3\cup A_4)\le\varepsilon^{2}m^{2}$.
	\end{definition}
	
	\begin{lemma}\label{lem:structure}
		Let $0<1/m\ll\xi,\zeta\ll\varepsilon'\ll\varepsilon_1\ll\varepsilon\ll1.$ Let $H$ be a digraph of order $m$ and let $Z\subseteq V(H)$ satisfy $|Z|\le\zeta m$ and $d_H^\pm(v)\ge(1/2-\xi)m$ for $v\notin Z$. If $H$ is not $\varepsilon'$-stable, then $H$ admits one of the configurations $\mathbf{EC}1(\varepsilon)$, $\mathbf{EC}2(\varepsilon)$ or $\mathbf{EC}3(\varepsilon,\varepsilon_1)$ in Definitions~\ref{def:EC1}-\ref{def:EC3}. The residual set $R$ can be chosen to contain $Z$, and every core vertex lies outside $Z$.
	\end{lemma}
	\begin{proof}
		Since $H$ is not $\varepsilon'$-stable, there are sets $\widehat U,\widehat W\subseteq V(H)$, each of size at least $(1/2-\varepsilon')m$, such that $e_H(\widehat U,\widehat W)\le(\varepsilon'm)^2$. Set $T=H-Z$, $t=|T|$, $U=\widehat U\setminus Z$ and $W=\widehat W\setminus Z$. Put $\eta=2(\xi+\zeta)$ and $\omega=2\varepsilon'$. By $|Z|\le \zeta m$, $\varepsilon'm\ge(1/2+2\varepsilon')|Z|$ and $t\ge m/2$, we have $t\ge(1-\zeta)m$, $|U|,|W|\ge(1/2-\omega)t$, $e_T(U,W)\le\omega^2t^2$, and $\delta^0(T)\ge(1/2-\eta)t$.
		Counting the in-neighbours of $W$ yields $(1/2-\eta)t|W|\le(t-|U|)|W|+\omega^{2}t^{2}$, while the analogous count of out-degrees on $U$ gives an upper bound on $|W|$. Consequently, $(1/2-\omega)t\le |U|,|W|\le(1/2+\eta+3\omega^2)t$. We then partition $V(T)$ into $T_1=U\setminus W$, $T_2=V(T)\setminus(U\cup W)$, $T_3=W\setminus U$ and $T_4=U\cap W$; since $|T_1|-|T_3|=|U|-|W|$ and $|T_2|-|T_4|=t-|U|-|W|$, the size bounds above imply that $\bigl||T_1|-|T_3|\bigr|,\bigl||T_2|-|T_4|\bigr|\le3\omega t$.
		
		For vertex sets $S$ and $S'$ in $T$, let $M_T(S,S')=|S||S'|-e_T(S,S')$ count missing ordered pairs, including loops when $S\cap S'\ne\emptyset$. The minimum degree condition and the bound on $e_T(U,W)$ yield that $M_T(U,V(T)\setminus W)\le |U|\bigl((1/2+\eta)t-|W|\bigr)+\omega^2t^2\le2\omega t^2\text{\ and\ }M_T(V(T)\setminus U,W)\le2\omega t^2.$
		These two rectangles consist of the eight ordered pairs indexed by $\mathcal I$ in Definition~\ref{def:EC3}: the first contains $(T_1,T_1)$, $(T_1,T_2)$, $(T_4,T_1)$, and $(T_4,T_2)$; the second contains $(T_2,T_3)$, $(T_2,T_4)$, $(T_3,T_3)$, and $(T_3,T_4)$. Thus there are at most $4\omega t^2$ missing ordered pairs in total. In the deletion counts below, each missing pair contributes once at its tail and once at its head.
		
		When $|T_4|\le\varepsilon_1t$, the opposite-size bounds give $|T_2|\le(\varepsilon_1+3\omega)t$ and $|T_1|,|T_3|\ge(1/2-\omega-\varepsilon_1)t$. Each of $T[T_1]$ and $T[T_3]$ has at most $2\omega t^2$ missing ordered pairs. Remove from each set every vertex missing more than $\sqrt\omega\, t$ in-neighbours or out-neighbours within that set; this removes at most $4\sqrt\omega\, t$ vertices from either set. Let $A\subseteq T_1$ and $B\subseteq T_3$ be the remaining sets, and set $R=V(H)\setminus(A\cup B)$. Then every vertex of $A$ (resp.\ $B$) misses at most $\sqrt\omega\, t$ neighbours in each direction within $A$ (resp.\ $B$). Moreover, $|A|,|B|\ge(1/2-\varepsilon_1-\omega-4\sqrt\omega)t \ge(1/2-\varepsilon)m$, $|R|\le\zeta m+(2\varepsilon_1+3\omega+8\sqrt\omega)t\le\varepsilon m$, and $e_H(A,B)\le e_T(U,W)\le\omega^2t^2$. Thus this case verifies all conditions of EC1.
		
		When $|T_4|>\varepsilon_1t$ and $|T_1|\le\varepsilon_1t$, we have  $|T_3|\le(\varepsilon_1+3\omega)t$, $|T_4|=|U|-|T_1|\ge(1/2-\omega-\varepsilon_1)t$ and $|T_2|=t-|W|-|T_1|\ge(1/2-\eta-3\omega^2-\varepsilon_1)t$. The directed pairs $T_4\to T_2$ and $T_2\to T_4$ together have at most $4\omega t^2$ missing ordered pairs. Delete every vertex whose in- or out-deficit to the opposite set exceeds $\sqrt\omega\,t$; at most $8\sqrt\omega\,t$ vertices are deleted. Let $A\subseteq T_4$ and $B\subseteq T_2$ be the retained sets. Then every retained vertex misses at most $\sqrt\omega\,t$ neighbours in each direction in the opposite set. In particular, $|A|,|B|\ge(1/2-\varepsilon_1-\omega-8\sqrt\omega)t\ge(1/2-\varepsilon)m$, and the same size estimates give $|R|\le \zeta m+(2\varepsilon_1+3\omega+8\sqrt\omega)t \le \varepsilon m$ for $R=V(H)\setminus(A\cup B)$. Furthermore, $e_H(A,A)\le e_T(U,W)\le\omega^2t^2\le \varepsilon^{2}m^{2}$. Thus this case verifies all conditions of EC2.
		
		In the remaining case, $|T_1|,|T_4|>\varepsilon_1t$. The opposite-size estimates imply that $|T_i|\ge (\varepsilon_1-3\omega)t$ for each $i\in[4]$. Since $|T_1|,|T_4|\le |U|-\varepsilon_1t,|T_3|=|W|-|T_4|,|T_2|=t-|W|-|T_1|$ and the bounds on $|U|$ and $|W|$, $|T_i|\le (1/2-\varepsilon_1+4\omega)t$ for each $i\in[4]$. For each $(i,j)\in I$, delete a vertex of $T_i$ if it misses more than $\sqrt\omega\,t$ out-neighbours in $T_j$, and a vertex of $T_j$ if it misses more than $\sqrt\omega\,t$ in-neighbours from $T_i$. Since the total number of missing pairs is at most $4\omega t^2$, this deletes at most $8\sqrt\omega\,t$ vertices. Denote the retained subsets by $A_1,\dots,A_4$, and let $R$ consist of all remaining vertices of $H$, including $Z$. The hierarchy ensures that $\varepsilon_1m/2\le|A_i|\le(1/2-\varepsilon_1/2)m$ for every $i$, that $|R|\le\varepsilon m$, and that $\bigl||A_1|-|A_3|\bigr|,\bigl||A_2|-|A_4|\bigr|\le\varepsilon m$. Every retained vertex misses at most $\sqrt\omega\,t\le\varepsilon\varepsilon_1m/2$ neighbours in each prescribed direction, so the degree conditions of EC3 hold. Finally, $A_1\cup A_4\subseteq U$ and $A_3\cup A_4\subseteq W$, whence $e_H(A_1\cup A_4,A_3\cup A_4)\le\omega^2t^2\le\varepsilon^2m^2$. This establishes EC3 and completes the proof.
	\end{proof}
	
	\subsection{Proof of Theorem \ref{thm:main}}\label{sec:3.4}
	
	We state a theorem, proved in Section~\ref{sec:recttools}, and assume it holds.
	
	\begin{theorem}\label{thm:partial}
		Let $0<1/n\ll\eta\ll 1/100$, and let $D$ be a strongly well-connected $d$-regular digraph on $n\le3d$ vertices. Suppose that there is a set $\mathrm{Ex}\subseteq V(D)$ with $|\mathrm{Ex}|\le\eta n$ and that $V(D)\setminus\mathrm{Ex}$ has row and column partitions $(S_i^0)_{i\in[3]}$ and $(T_i^0)_{i\in[3]}$. For every $i\in[3]$ suppose that both $|S_i^0|$ and $|T_i^0|$ lie in $[d-\eta n,d+\eta n]$ and that $d_D^+(v,T_i^0)\ge d-\eta n$ for all $v\in S_i^0$ and $d_D^-(w,S_i^0)\ge d-\eta n$ for all $w\in T_i^0$. Then $D$ contains a Hamilton cycle.
	\end{theorem}
	We now complete the proof of Theorem~\ref{thm:main}.
	\begin{proof}[\textbf{Proof of Theorem~\ref{thm:main}}]
		Choose the constants according to the hierarchy of Section~\ref{sec:constants}, taking $\varepsilon$ sufficiently small for Theorem~\ref{thm:partial} with $\eta=10\varepsilon$, and let $n_0$ be sufficiently large. If $d\ge n/2$, then Ghouila-Houri's theorem applies; otherwise $n/3\le d<n/2$. When $D_0$ is a robust $(\nu,\tau)$-out-expander, Lemma~\ref{thm:robustHam} gives a Hamilton cycle. In the remaining case, Lemma~\ref{lem:balancing} provides a path system $Q$ of at most $12\nu n+2$ bad arcs whose contraction yields a balanced $(2\nu,\tau)$-good partition with nonempty off-diagonal classes; the numerical estimates on the contracted digraph $D=D_0/Q$ are collected in Proposition~\ref{prop:contracted-estimates} and Proposition~\ref{prop:aux-estimates}.
		Definition~\ref{def:auxiliary} then constructs the two auxiliary families $\{H_i(\rho)\}$ with $i\in[2]$. If $H_1(\mathrm{id})$is $\varepsilon'$-stable, Lemmas~\ref{thm:robustHam} and \ref{lem:stable} yield a Hamilton cycle in it. Let $\sigma_1$ be the successor permutation of its labels. If $H_2(\sigma_1)$ is also $\varepsilon'$-stable, Lemma~\ref{lem:nonextremal} gives a Hamilton cycle of $D_0$. Otherwise, by the relabeling following Lemma~\ref{lem:nonextremal}, we may assume that $H_1=H_1(\mathrm{id})$ is not$\varepsilon'$-stable. Apply Lemma~\ref{lem:structure} to $H_1$ with $\xi=5\lambda$, $\zeta=32\nu/\lambda$ and $Z=Z_1(\mathrm{id})$; its hypotheses follow from Proposition~\ref{prop:aux-estimates}. We obtain EC1, EC2 or EC3, with every core vertex unmarked. For the rest of the section put $L:=\lambda n+q+1$ and choose the constants so that $q$, $|Z_0|$, $L$ and $16\nu n+q$ are all at most $\varepsilon^2n$; in particular, every core vertex has both auxiliary degrees at least $d-L$, and $m_2\ge d-\varepsilon^2n$.
		
		The three configurations share a common completion step. To map the vertices of $H_1$ back to $D_0$, we use the source and target maps $s_1$ and $t_1$ from Definition~\ref{def:auxiliary}, together with the following claim.
		\begin{claim}\label{cla:common-completion}
			Suppose that $K=V(H_1)\setminus R$ admits two partitions $K=P_1\cup P_2=Q_1\cup Q_2$ such that $d-4\varepsilon n\le |P_i|,|Q_i|\le d+\varepsilon n$ for every $i\in[2]$, every $u\in P_i$ satisfies $d^+_{Q_i}(u)\ge d-5\varepsilon n$ in $H_1$, and every $v\in Q_i$ satisfies $d^-_{P_i}(v)\ge d-5\varepsilon n$ in $H_1$. If $m_2\le d+6\varepsilon n$, then $D_0$ contains a Hamilton cycle.
		\end{claim}
		\begin{proof}
			Let $K=V(H_1)\setminus R$ be the union of the cores, where $|R|\le\varepsilon m_1$. Each vertex $z$ of $D$ represents a path of $D_0$, with at most $q$ contracted arcs in total. Let $E\subseteq V(D_0)$ consist of all original vertices on non-trivial represented paths, the singleton source and target representatives of the vertices in $R$, and the original marked set $Z_0$. Since at most $q$ represented paths are non-trivial and together contain at most $2q$ original vertices, we have $|E|\le2q+2|R|+|Z_0|\le3\varepsilon n$. Every singleton source or target representative of a core vertex lies outside $Z_0$: its auxiliary vertex is unmarked, and the injectivity of the source and target maps, together with their agreement on ordinary auxiliary vertices, ensures that it is not representative of a residual vertex. A singleton in the old $V_{12}$ plays only a source role in $H_1$, one in the old $V_{21}$ only a target role, and one in the old $V_{11}$ both roles at the same ordinary auxiliary vertex. Hence no singleton core representative is also a representative of a residual auxiliary vertex. Thus every singleton core representative lies outside $E$. Every vertex outside $E$ is a singleton item with its original coordinates. If it lies in $V_{1*}$ or $V_{*1}$, its corresponding auxiliary vertex lies in $K$.
			
			We may therefore assign coordinates to every vertex outside $E$ as follows. If $v\in V_{1*}$, give it row $i$ where $s_1^{-1}(v)\in P_i$. If $v\in V_{2*}$, give it row $3$. Similarly, if $v\in V_{*1}$, give it column $i$ where $t_1^{-1}(v)\in Q_i$. If $v\in V_{*2}$, give it column $3$. Denote the resulting partial rows and columns by $S_1^0,S_2^0,S_3^0$ and $T_1^0,T_2^0,T_3^0$. At most $q$ members of each auxiliary partition have non-trivial representatives, so $|P_i|-q\le|S_i^0|\le|P_i|$ and $|Q_i|-q\le|T_i^0|\le|Q_i|$ for $i\in[2]$, and $m_2-q-|E|\le|S_3^0|,|T_3^0|\le m_2$; by hypothesis all six sizes differ from $d$ by at most $10\varepsilon n$. For $i\in[2]$, every vertex of $S_i^0$ has at least $d-5\varepsilon n$ auxiliary out-neighbours in $Q_i$; discarding the at most $q$ nontrivial target representatives leaves at least $d-5\varepsilon n-q\ge d-6\varepsilon n$ distinct neighbours in $T_i^0$ in the original digraph, and the incoming estimate for $T_i^0$ is identical. A vertex of $S_3^0$ has at least $d-\lambda n$ original out-neighbours in the original second column, and removing $E$ leaves at least $d-\lambda n-|E|\ge d-4\varepsilon n$ in $T_3^0$; the corresponding incoming bound holds for every vertex of $T_3^0$. Thus all hypotheses of Theorem~\ref{thm:partial} hold with exceptional set $E$ and parameter $10\varepsilon$, and that theorem yields a Hamilton cycle in $D_0$.
		\end{proof}
		
		It remains to verify that each of the three extremal cases satisfies the hypotheses of Claim \ref{cla:common-completion}.
		
		\smallskip
		
		\textbf{Case EC1:}
		Let $A$, $B$ and $R$ be the EC1 partition, and put $a=|A|$, $b=|B|$, $r=|R|$. Every vertex of $A\cup B$ is unmarked and hence has auxiliary in- and out-degree at least $d-L$. Summing out-degrees in $A$ and using $e_{H_1}(A,B)\le\varepsilon^2m_1^2$ gives $a(d-L)\le a(a-1+r)+\varepsilon^2m_1^2$. Since $a\ge m_1/3$, it follows that $a\ge d-L-r-3\varepsilon^2m_1\ge d-2\varepsilon n$. The same argument applied to in-degrees in $B$ gives $b\ge d-2\varepsilon n$. Conversely, the internal core degree condition and $\Delta^0(H_1)\le d$ imply $a,b\le d+\varepsilon n$. Since $m_1\ge a+b$, we have $m_2=n-q-m_1\le n-2d+4\varepsilon n\le d+4\varepsilon n$. Taking $P_1=Q_1=A$ and $P_2=Q_2=B$, the EC1 degree condition gives $d^\pm_{P_i}(v)\ge|P_i|-\varepsilon m_1\ge d-3\varepsilon n$ for every $v\in P_i$, so all conditions of Claim \ref{cla:common-completion} are satisfied.
		
		\smallskip
		
		\textbf{Case EC2:}
		Let $A$, $B$ and $R$ be the EC2 partition. Write $a=|A|$, $b=|B|$, $r=|R|$ and $m=m_1$. The EC2 size conditions give $a,b\ge m/3$, $|a-b|\le2\varepsilon m$ and $r\le\varepsilon m$. Summing out-degrees over $A$ and using the sparse diagonal gives $a(d-L)\le e_{H_1}(A,A)+ab+ar\le\varepsilon^2m^2+ab+ar$, hence $b\ge d-L-r-3\varepsilon^2m\ge d-2\varepsilon n$ and $a\ge b-2\varepsilon m\ge d-4\varepsilon n$. The EC2 cross-degree conditions together with $\Delta^0(H_1)\le d$ give $a,b\le d+\varepsilon n$. It follows that $m_1\ge2d-6\varepsilon n$ and $m_2=n-q-m_1\le n-2d+6\varepsilon n\le d+6\varepsilon n$. Taking $P_1=A$, $P_2=B$, $Q_1=B$ and $Q_2=A$, every prescribed cross-degree is at least $\min\{a,b\}-\varepsilon m\ge d-5\varepsilon n$, so all conditions of Claim \ref{cla:common-completion} are satisfied.
		
		\smallskip
		
		\textbf{Case EC3:}
		Let $A_1,\ldots,A_4,R$ be the EC3 partition, and put $m=m_1$ and $r=|R|$. Group the cores into $U=A_1\cup A_4$, $V=A_2\cup A_3$, $X=A_1\cup A_2$ and $Y=A_3\cup A_4$. The eight ordered pairs specified in EC3 are exactly those comprising $U\to X$ and $V\to Y$; every vertex has degree at least $(1-\varepsilon)$ times the size of the opposite side in either prescribed direction, while $e_{H_1}(U,Y)\le\varepsilon^2m^2$. Write $u=|U|$, $v=|V|$, $x=|X|$ and $y=|Y|$. The opposite-core size conditions give $|u-v|,|x-y|\le2\varepsilon m$ and $|u-x|,|v-y|\le\varepsilon m$. Since $u+v=x+y=m-r$, all four quantities are at least $m/3$. Since core vertices are unmarked, counting out-degrees over $U$ and in-degrees over $Y$ gives $u(d-L)\le ux+\varepsilon^2m^2+ur$ and $y(d-L)\le vy+\varepsilon^2m^2+ry$. Hence $x,v\ge d-L-r-3\varepsilon^2m\ge d-2\varepsilon n$, and therefore $u,y\ge d-3\varepsilon n$; the prescribed dense degrees and $\Delta^0(H_1)\le d$ also give $u,v,x,y\le d/(1-\varepsilon)\le d+\varepsilon n$. We conclude that each of $u,v,x,y$ lies between $d-3\varepsilon n$ and $d+\varepsilon n$, and that $m_2=n-q-m\le n-2d+6\varepsilon n\le d+6\varepsilon n$. Taking $P_1=U$, $P_2=V$, $Q_1=X$ and $Q_2=Y$, the EC3 degree conditions give each prescribed degree at least $(1-\varepsilon)\min\{u,v,x,y\}\ge d-4\varepsilon n$, so all conditions of Claim \ref{cla:common-completion} are satisfied.
	\end{proof}
	
	\section{Hamilton cycles in the extremal case}\label{sec:recttools}
	We now prove Theorem~\ref{thm:partial}. Throughout, $D$ is a simple loopless $d$-regular digraph of order $n\le 3d$, and a matching is a set of pairwise vertex-disjoint arcs, strong well-connectivity is assumed whenever required. For $\mathrm{Rect}(\kappa,\eta)$ we assume $0<1/n\ll\eta\ll\kappa\le1/4$: we first fix the degree constant and any bounded integer parameters, then choose the auxiliary constants and the error parameter, and finally take $n$ sufficiently large. In particular, when using $\mathrm{Rect}(\alpha,2\eta)$, the constant $\alpha$ is fixed before $\eta$.
	
	A $3\times 3$ row-column partition consists of two partitions $V(D)=S_1\cup S_2\cup S_3=T_1\cup T_2\cup T_3$, with cells $W_{ij}=S_i\cap T_j$. For a vertex $v$, let $\operatorname{row}(v)$ and $\operatorname{col}(v)$ be its row and column indices. An arc from $S_i$ to $T_j$ has type $ij$ and is good if $i=j$ and bad otherwise. Put $h_i=|S_i|-|T_i|$ for $i\in[3]$ and $H=\sum_{i=1}^{3}\max\{h_i,0\}$. Since there are three indices and $\sum_i h_i=0$, we have $H=\max_i|h_i|$. The partition is \emph{balanced} if $h_i=0$ for every $i$. By regularity,
	\begin{equation}\label{eq:flux}
		d h_i=\sum_{j\ne i}e_D(S_i,T_j)-\sum_{j\ne i}e_D(S_j,T_i)
		\qquad (i\in[3]).
	\end{equation}
	We write $\mathbf h=(h_1,h_2,h_3)$ and denote the standard basis vectors of $\mathbb Z^3$ by $\mathbf e_i$.
	The \emph{support graph} is the undirected graph on $[3]$ in which distinct indices $i$ and $j$ are adjacent if and only if $W_{ij}\cup W_{ji}\ne\emptyset$. A vertex of either cell witnesses the support edge $ij$. If $I$ is the vertex set of a connected component, then $\bigcup_{i\in I}S_i=\bigcup_{i\in I}T_i$, so
	\begin{equation}\label{eq:component}
		\sum_{i\in I}h_i=0.
	\end{equation}
	In particular, an index $i$ is isolated exactly when $S_i=T_i$. We call such an index \emph{genuinely diagonal}.
	
	\begin{definition}\label{def:R}
		For $0<\kappa\le1/4$ and $\eta>0$, a $3\times 3$ row-column partition satisfies $\mathrm{Rect}(\kappa,\eta)$ if, for every $i\in[3]$, we have $d-\eta n\le |S_i|,|T_i|\le d+\eta n$, $d_D^+(v,T_i)\ge\kappa d$ for all $v\in S_i$, and $d_D^-(w,S_i)\ge\kappa d$ for all $w\in T_i$. Moreover, there is an exceptional set $\mathrm{Ex}\subseteq V(D)$ with $|\mathrm{Ex}|\le\eta n$ such that $d_D^+(v,T_i)\ge d-\eta n$ for all $v\in S_i\setminus \mathrm{Ex}$ and $d_D^-(w,S_i)\ge d-\eta n$ for all $w\in T_i\setminus \mathrm{Ex}$.
	\end{definition}
	Fix an exceptional set $\mathrm{Ex}$ witnessing $\mathrm{Rect}(\kappa,\eta)$. A vertex outside $\mathrm{Ex}$ is called \emph{typical}. We have $|h_i|\le 2\eta n$ for all $i$ and hence $H\le2\eta n$. The bad directional degrees $b_D^+(v)=d-d_D^+(v,T_{\row(v)})$ and $b_D^-(v)=d-d_D^-(v,S_{\col(v)})$ are both at most $(1-\kappa)d$, and at most $\eta n$ for a typical vertex. For a given path system $\mathbb{Q}$, we still use the item representing $P$ to inherit the row of $\operatorname{last}(P)$, the column of $\operatorname{first}(P)$, its incoming arcs from $\operatorname{first}(P)$, and its outgoing arcs from $\operatorname{last}(P)$. We shall also use the $3$-row, $3$-column case of \cite[Lemma~4.10]{LPY2024}.
	
	\begin{lemma}[\cite{LPY2024}]\label{lem:balanceidentity3}
		Let $\mathcal{P}=\{W_{ij} : i,j \in [3]\}$ be a row-column partition of a digraph $D$ and let $\mathcal{Q}$ be a path system consisting of bad arcs. If $e_Q(S_i,V(D))-e_Q(V(D),T_i)=h_i$ for every $i\in[3]$, then the partition $\mathcal P'$ obtained by contracting $\mathcal{Q}$ with respect to $\mathcal P$ is balanced.
	\end{lemma}
	Here the divergence of the selected arcs is the triple $(e_{\mathcal Q}(S_i,V(D))-e_{\mathcal Q}(V(D),T_i))_{i=1,2,3}$. Contracting $\mathcal Q$ removes the tails of its arcs as row representatives and their heads as column representatives, so the new imbalance vector is $\mathbf h$ minus this triple; balance after contraction is thus equivalent to the selected arcs having divergence $(h_1,h_2,h_3)$. By Lemma~\ref{lem:contraction}, each item's assigned out- and in-degrees are, as in the non-extremal case, at least those of its last and first vertices minus $e(\mathcal Q)$, and every Hamilton cycle in the contracted digraph lifts to one in $D$.

	\subsection{Balanced partitions}
	We first show that if $D$ has a balanced partition and connected support graph, then $D$ contains a Hamilton cycle. The auxiliary step below finds a Hamilton cycle in a digraph that is nearly complete outside a small exceptional set.
	\begin{lemma}\label{lem:HC}
		Let $0<1/r\ll\theta\ll\mu\le 1$. Let $F$ be a digraph on $r$ vertices with $\delta^0(F)\ge\mu r$ and $Z\subseteq V(F)$ has size at most $\theta r$. If $d_F^\pm(v)\ge(1-\theta)r$ for every $v\notin Z$, then $F$ has a Hamilton cycle.
	\end{lemma}
	\begin{proof}
		For each $z\in Z$, greedily choose an in-neighbour $p_z$ and an out-neighbour $q_z$ outside $Z$ so that the paths $p_z z q_z$ are pairwise vertex-disjoint. At each choice, exclude $Z$ and all already chosen endpoints. Fewer than $3\theta r<\mu r$ vertices are excluded, so the semi-degree bound guarantees the choices. Contract these paths. Every first and last representative lies outside $Z$. Lemma~\ref{lem:contraction} gives minimum semi-degree at least $(1-\theta)r-2|Z|=r'-\theta r\ge r'/2$, where $r'=r-2|Z|$. The contracted digraph is strongly connected, since a cut with no arcs directed from one side to the other would have both sides of size at least $r'/2+1$, by the out-degree on the first side and the in-degree on the second. By Theorem \ref{thm:ghouila-houri}, it has a Hamilton cycle. Expanding the contracted paths gives a Hamilton cycle in $F$.
	\end{proof}
	
	The proof of the following lemma also uses Lemma \ref{lem:contraction}. Since the contraction method is identical to that in Section \ref{sec:main-proof}, the lemma remains valid for the $3\times 3$ row-column partition. Moreover, all other cases in this section yield a Hamilton cycle of $D$ by contracting the path system and then applying the lemma below. Hence this lemma is the key in Section \ref{sec:recttools}.
	
	\begin{lemma}\label{lem:completion}
		Let $D$ admit a partition satisfying $\operatorname{Rect}(\kappa,\eta)$, and let $\mathcal{Q}$ be a path system with at most $10\eta n$ arcs. Suppose the partition obtained by contracting $\mathcal{Q}$ is balanced and its support graph is connected. Then $D$ has a Hamilton cycle.
	\end{lemma}
	\begin{proof}
		Write $D^*$ for the contraction of $\mathcal{Q}$, and put $r_i=|S_i^*|=|T_i^*|$ for the induced rows and columns.
		By Lemma \ref{lem:contraction} and $\mathrm{Rect}(\kappa,\eta)$, we have that $ d-11\eta n\le r_i\le d+\eta n$ and $r_i\ge n/4$. Mark an item if its first or last original vertex belongs to $\mathrm{Ex}$. At most $\eta n$ items are marked. The assigned good degrees in $D^*$ are at least $\kappa d-10\eta n$ and, for unmarked items, at least $d-11\eta n$. For each $i\in[3]$, identify the vertices of $S_i^*$ and $T_i^*$ bijectively with $[r_i^*]$ by writing $S_i^*=\{s_a:a\in[r_i^*]\}$ and $T_i^*=\{t_a:a\in[r_i^*]\}$, so that every vertex of $W_{ii}^*=S_i^*\cap T_i^*$ receives the same label in both sets. For any such labelling, construct an auxiliary digraph $J_i$ on vertex set $[r_i^*]$, with $ab\in E(J_i)$ if and only if $a\neq b$ and $s_at_b\in E(D^*)$. At most $2\eta n$ indices involve a marked representative. Then $\delta^0(J_i)\ge \kappa d-10\eta n-1\ge(\kappa/4)r_i^*$, while every unmarked vertex has semi-degree at least $r_i^*-22\eta n-1$ in $J_i$. Hence Lemma~\ref{lem:HC}, with parameters $\mu=\kappa/4$ and $\theta=100\eta$, applies to every $i\in[3]$. Consequently, each auxiliary digraph admits a Hamilton cycle. Taking a Hamilton cycle in each $J_i$ gives a set of good arcs in which every vertex of $S_i^*$ has exactly one outgoing arc and every vertex of $T_i^*$ has exactly one incoming arc. The union of these three arc sets forms a spanning cycle factor $\mathcal{C}$ of $D^*$ consisting entirely of good arcs.
		
		Fix $i\in[3]$ and delete all selected arcs whose tails lie in $S_i^*$. Their heads are exactly the vertices of $T_i^*$, so the affected cycles are cut into precisely $r_i^*$ vertex-disjoint paths (possibly singletons), each starting in $T_i^*$ and ending in $S_i^*$. Regard these paths as auxiliary vertices, with their last vertices as sources and first vertices as targets. These auxiliary vertices satisfy the same degree conditions as $J_i$, so Lemma~\ref{lem:HC} applies again and yields a Hamilton cycle connecting them. Upon expansion, all affected cycles merge into a single cycle while all other cycles remain unchanged; in particular, the operation never splits an existing cycle. Perform this operation for each $i\in[3]$. Once all vertices of $S_i^*\cup T_i^*$ lie on one cycle, they remain on a single cycle after every subsequent operation. An edge $ij$ of the support graph is witnessed by a vertex in $W_{ij}^*$, so the corresponding cycles coincide. Since the support graph is connected, all vertices must lie on the same cycle. That cycle covers $D^*$, expanding $\mathcal{Q}$ then yields the required Hamilton cycle of $D$.
	\end{proof}
	
	\paragraph{Disconnected support.}
	For the rest of this subsection let $D$ be a strongly well-connected $d$-regular digraph on $n\le3d$ vertices with a partition satisfying $\mathrm{Rect}(\kappa,\eta)$, where $d\gg\kappa\gg\eta$. Take $1$ to be an isolated index; then $S_1=T_1$, and balance gives $|W_{23}|=|W_{32}|=:k$. A path system is \emph{balanced} if its contraction balances the partition and \emph{connected} if the contracted support graph is connected. A prescribed pair of vertex-disjoint arcs is called a pair of \emph{roots}, and two families of arcs are \emph{cross-intersecting} if every arc of one meets every arc of the other (arcs within a family need not be disjoint). We record several structural properties used later.
	
	\begin{proposition}\label{pro:cross-centre}
		Let $\mathcal A$ and $\mathcal B$ be two cross-intersecting families of arcs, each containing at least three arcs, all crossing the same bipartition of the vertex set, with at most one arc between any two vertices within each family. Then some vertex lies on every arc of both families.
	\end{proposition}
	\begin{proof}
		Suppose $\mathcal A$ contains two vertex-disjoint arcs. Since all arcs cross the same bipartition, at most two arcs of $\mathcal B$ can meet both, contradicting $|\mathcal B|\ge3$. Thus the arcs of $\mathcal A$ are pairwise intersecting. As their underlying edges form a bipartite graph, they have a common endpoint $v$. Since $|\mathcal A|\ge3$, every arc of $\mathcal B$ must contain $v$ to meet every arc of $\mathcal A$. Hence $v$ lies on every arc of both families.
	\end{proof}
	
	\begin{proposition}\label{pro:ten-arcs}
		Suppose $d$ is sufficiently large and $V(D)\setminus X$ is partitioned into $U_1,U_2,U_3$, where $|X|\le2$ and $|U_i|\ge111$ for $i\in[3]$. At least one family $E_D(U_i,U_j)$ with $i\ne j$ contains a matching of $10$ arcs.
	\end{proposition}
	\begin{proof}
		Otherwise, for each ordered pair $(i,j)$ with $i\ne j$, take a maximum matching in $E_D(U_i,U_j)$. Enlarge $X$ by adding the endpoints of these six matchings, and put $s=|X|\le 2+6\cdot18=110$. Each $U_i\setminus X$ is nonempty since $|U_i|\ge111$. By maximality of the matchings, no arc joins two distinct sets $U_i\setminus X$ and $U_j\setminus X$. Put $t_i=|U_i\setminus X|$ and $c_i=d+1-t_i$. A vertex of part $i$ sends arcs only to its own part and to $X$, so $t_i\ge d+1-s$ and $c_i\le s$, while $\sum_i c_i=3d+3-(n-s)\ge s+3$. If $c_i>0$, each vertex of part $i$ sends at least $c_i$ arcs to $X$, so the total in-degree of $X$ gives $sd\ge\sum_{i:c_i>0}t_ic_i\ge(d+1-s)(s+3)>sd$, a contradiction.
	\end{proof}
	
	We call an arc of a fixed matching \emph{fresh} if it avoids the indicated vertices. For a ten-arc matching, a fresh arc exists whenever at most four vertices are forbidden.
	
	\begin{proposition}\label{pro:exterior-degree}
		Let $U,R,Z\subseteq V(D)$ with $Z\cap U=\emptyset$. If every out-neighbour (resp. in-neighbour) outside $U$ of every vertex of a nonempty $U\setminus R$ lies in $Z$, then $|U|\ge d+1-|Z|$, with all such arcs between $U\setminus R$ and $Z$ present at equality. Moreover, if $|R|\le2$, $|Z|\le3$, and some $z\in Z$ has more than $4$ neighbours outside $U$ in the opposite direction, equality cannot hold.
	\end{proposition}
	\begin{proof}
		For $v\in U\setminus R$, its neighbours in the chosen direction lie either in $U$ or in $Z$, whence $d\le|U|-1+|Z|$, i.e. $|U|\ge d+1-|Z|$. At equality, all arcs in that direction from $U\setminus R$ to $Z$ are present. If equality held, then $z\in Z$ would have at least $|U|-|R|=d+1-|Z|-|R|\ge d-4$ neighbours in $U$ in the opposite direction and more than $4$ outside $U$, so its degree would exceed $d$, a contradiction.
	\end{proof}
	
	Next, we construct a short balanced path system with connected contracted support, treating $k\ge2$, $k=1$, and $k=0$ in turn.
	
	\begin{lemma}\label{lem:opening}
		Let $D$ be a digraph described above with a balanced partition satisfying $\mathrm{Rect}(\kappa,\eta)$ and $S_1=T_1=U_1$. There is a balanced path system with at most three arcs whose contracted support graph has an edge incident with $1$. If $|W_{23}|= |W_{32}|\ge2$, the path system can be chosen so that the contracted support graph is connected.
	\end{lemma}
	\begin{proof}
		Write $E_{ij}=E_D(S_i,T_j)$, $e_{ij}=|E_{ij}|$, $I_i=E_{i1}$ and $O_i=E_{1i}$ for $i=2,3$. By regularity and balance, the total out-degree of $S_i$ equals the total in-degree of $T_i$, that is,
		\begin{equation}\label{eq:opening1}
			e_{23}-e_{32}=e_{12}-e_{21}=e_{31}-e_{13}.
		\end{equation}
		Two vertex-disjoint arcs, one in $I_i$ and one in $O_i$, form a balanced two-arc path system whose contracted support graph has an edge incident with $1$. If $k:=|W_{23}|=|W_{32}|\ge2$, at most two of the $2k$ vertices of $W_{23}\cup W_{32}$ are used, so the contracted support also has the edge $23$ and is connected. We may therefore assume that each pair $I_i,O_i$ is cross-intersecting.
		
		By strong well-connectivity across $U_1$ and its complement, there are two vertex-disjoint arcs across this cut in opposite directions. They belong to $I_i$ and $O_j$ for distinct $i,j\in\{2,3\}$. If they are $rp\in I_i$ and $qs\in O_j$, where $p,q\in U_1$, any $tu\in E_{ji}$ other than $sr$ completes them to a balanced three-arc path system. The row indices exclude $t=r$ and the column indices exclude $u=s$. The only possible identifications between $tu$ and the roots are $t=s$ and $u=r$. Since both do not occur together, the three arcs form paths, and each path containing a root has exactly one endpoint in $U_1$. In particular, the contraction has a support edge incident with $1$.
		
		Now we show that the disjoint roots $rp\in I_i$ and $qs\in O_j$ with $i\ne j$ can be chosen so that $E_{ji}$ contains an arc other than $sr$. Suppose no such choice is possible. After interchanging $2,3$ if necessary, fix disjoint roots $rp\in I_2$ and $qs\in O_3$. Then $e_{32}\le1$. If $e_{23}\ge3$, any disjoint roots in $I_3,O_2$ would admit a completing arc of type $23$, contrary to assumption. Thus $I_3,O_2$ are cross-intersecting in this case. By \eqref{eq:opening1} and $e_{21},e_{13}\ge1$, we have $e_{31},e_{12}\ge3$. Proposition~\ref{pro:cross-centre} gives a common centre for these families. Recall that each pair $I_i,O_i$ is cross-intersecting. $rp$ meets every arc of $O_2$ and $qs$ meets every arc of $I_3$. By $e_{31},e_{12}\ge3$ and Proposition~\ref{pro:cross-centre}, both roots would contain the common centre, a contradiction. Thus $e_{23}\le2$.
		By $e_{32}\le1$ and \eqref{eq:opening1}, $|e_{1i}-e_{i1}|\le2$ for $i=2,3$.
		
		Call a pair $I_i,O_i$ large if both families have at least three arcs, and small otherwise. For each large pair, let $p_i$ be its common centre given by Proposition~\ref{pro:cross-centre}. If $p_i\notin U_1$, then $p_i\in S_i\cap T_i$, and we move both its coordinates to $1$. The new classes $U_1',S_i',T_i'$ remain balanced. Call the bad arcs of types $S_i'\to\{p_i\}$ and $\{p_i\}\to T_i'$ for large pairs principal. A formerly good arc that becomes bad must meet a moved centre and is then principal. Arcs of an original large pair either remain principal or become internal to $U_1'$. Note that each family of a small pair has at most four arcs. Thus there are at most $4\cdot4+3=19$ non-principal bad arcs, coming from the small pairs and the original types $23,32$. Moreover, in a large row $S_i'$ only the original type $ij$, where $\{i,j\}=\{2,3\}$, can contribute non-principal bad out-arcs.
		
		A vertex of $U_1'$ that is neither a centre nor a tail of a non-principal bad arc has all its out-neighbours in $U_1'$. Since $d$ is sufficiently large, such a vertex exists, and $|U_1'|\ge d+1$. Put $r_i'=|S_i'|=|T_i'|$. Since $r_i'\ge d-\eta n-1>19$, there exists a vertex of $S_i'$ avoids all non-principal tails. It sends only to $T_i'$ if the pair is small, and only to $T_i'\cup\{p_i\}$ if it is large. Hence $r_i'\ge d$ for a small pair and $r_i'\ge d-1$ for a large pair.
		If a large pair had $r_i'=d-1$, at least $d-1-e_{ij}$ vertices of $S_i'$ would have to send to $p_i$, since they have no non-principal bad out-arcs and $|T_i'|=d-1$. If $p_i$ was not moved, it has at least $\kappa d\ge e_{ij}+2$ in-neighbours in $U_1'$. If $p_i$ was moved, all $e_{1i}$ original arcs of $O_i$ give in-neighbours in $U_1'$. For $i=2$, \eqref{eq:opening1} gives $e_{12}-e_{23}=e_{21}-e_{32}\ge2$. For $i=3$, we have $e_{13}-e_{32}\ge2$. Thus, whether or not $p_i$ was moved, its in-degree is at least $(d-1-e_{ij})+(e_{ij}+2)=d+1$. This contradiction shows $r_2',r_3'\ge d$. It follows that $n=|U_1'|+r_2'+r_3'\ge3d+1$, a contradiction.
		
		We can thus choose disjoint roots and a completing arc to obtain a balanced three-arc system whose contracted support graph has an edge incident with $1$. It remains to verify connectivity after contraction, i.e. the effect on $W_{23}\cup W_{32}$. If some vertex of $W_{23}\cup W_{32}$ is unused, it witnesses the support edge $23$, giving connectivity. Otherwise all four exterior vertices are distinct and exhaust $W_{23}\cup W_{32}$, so $|W_{23}|=|W_{32}|=2$. After relabeling we may assume $i=2,j=3$, so $r,s\in W_{23}$ and $t,u\in W_{32}$. The items $rp,qs,tu$ have coordinates $(1,3),(2,1),(3,2)$, whose support edges form a triangle. Hence the contracted support graph is connected.
	\end{proof}
	
	\begin{lemma}\label{lem:general-single-pair}
		Let $D$ be a digraph described above with a balanced partition satisfying $\mathrm{Rect}(\kappa,\eta)$. If the partition has exactly five nonempty parts, namely $W_{11}=U_1$, $W_{22}=U_2$, $W_{33}=U_3$, $W_{23}=\{x\}$, and $W_{32}=\{y\}$, then $D$ contains a balanced path system of at most five arcs whose contracted support graph is connected. Consequently, $D$ has a Hamilton cycle.
	\end{lemma}
	\begin{proof}
		Write $E_{ij}=E_D(S_i,T_j)$, $e_{ij}=|E_{ij}|$, $I_i=E_{i1}$ and $O_i=E_{1i}$ for $i=2,3$. By regularity and balance, \eqref{eq:opening1} still holds. Every assigned good degree is at least $\kappa d$, so the bad degree in either direction is at most $(1-\kappa)d$. Moreover, $\mathrm{Rect}(\kappa,\eta)$ yields $|U_i|\ge d-\eta n$ for all $i$.
		
		Suppose no balanced path system of at most five arcs has connected contracted support. A disjoint pair from $I_i,O_i$ would form such a system unless its exterior endpoints are exactly $x$ and $y$. Otherwise one of these vertices remains unused, witnessing the support edge $23$, and the two roots witness an edge incident with $1$. Thus the only possible disjoint pairs of this form are $xp,qy$ from $I_2,O_2$ and $yp,qx$ from $I_3,O_3$, where $p,q\in U_1$ are distinct. Since each $|U_i|\ge d-\eta n\ge111$ for sufficiently large $d$, Proposition~\ref{pro:ten-arcs} with $X=\{x,y\}$ supplies a ten-arc matching $M$ between two blocks.
		
		We use reversal to mean reversing all arcs and transposing the row and column coordinates. This preserves the hypotheses and transposes the coordinates of each item of a reversed path system, thus preserving balance and support connectivity. If reversal is followed by interchanging $2,3$, the cells containing $x$ and $y$ and the matching direction $U_2\to U_3$ are preserved relative to the new labels.
		
		\smallskip
		
		\noindent\textbf{Case 1. The matching meets $U_1$.}
		By reversal, interchanging $2,3$ and renaming $x,y$ as needed, we may take $M\subseteq E_D(U_1,U_2)$. Any arc of $I_2$ and a fresh arc of $M$ form a forbidden two-arc system, so $I_2=\emptyset$. Hence $e_{23}-e_{32}=e_{12}>0$.
		
		First, $E_D(U_3,U_1)=\emptyset$. Otherwise take $rp\in E_D(U_3,U_1)$, $tu\in E_{23}$, and $qs\in M$ avoiding $p,t,u$. The arcs $rp,qs,tu$ are balanced and disjoint except possibly $u=r$, where $tu$ extends $rp$. Then $qs$ witnesses $12$ in the support graph and the unused $y$ witnesses $23$, a contradiction. By $I_2=\emptyset$ and $E(U_3,U_1)=\emptyset$, every arc entering $U_1$ from outside must originate at $y$. Since $y$ has at least $\kappa d$ good out-neighbours in $T_3$, Proposition~\ref{pro:exterior-degree} gives $|U_1|\ge d+1$.Strong well-connectivity supplies an arc $yp$ entering $U_1$. If there were an arc from $U_2$ to $U_3$, it would form a balanced three-arc system of connected support with $yp$ and a fresh arc of $M$, leaving $x$ unused. Hence $E_D(U_2,U_3)=\emptyset$. A vertex of $U_2$ can now send outside $U_2$ only to $x,y$. Since $x$ has at least $\kappa d$ good in-neighbours in $S_3$, Proposition~\ref{pro:exterior-degree} gives $|U_2|\ge d$. By $|U_1|+|U_2|+|U_3|+2=n\le 3d$, there is $|U_3|\le d-3$. Every vertex of $U_3$ has at most $|U_3|$ good out-neighbours and sends no arc to $U_1$. Therefore, by $d/2-1\le |U_3|\le d-3$, we have $e_{32}\ge |U_3|(d-|U_3|)\ge \min\{(d/2-1)^2,3(d-3)\}=3(d-3)>2(1-\kappa)d$. By $E(U_2,U_3)=\emptyset$, every arc in $E_{23}$ is incident with $x$. So $e_{23}\le b_D^+(x)+b_D^-(x)\le 2(1-\kappa)d$. This contradicts $e_{23}-e_{32}=e_{12}>0$.
		
		\smallskip
		
		\noindent\textbf{Case 2. The matching runs between $U_2$ and $U_3$.} By relabeling $2$ and $3$ if necessary, assume that $M\subseteq E_D(U_2,U_3)$. There cannot be vertex-disjoint roots in $I_3$ and $O_2$, since together with a fresh arc of $M$ they would form a balanced three-arc system with connected contracted support: the vertex $x$ remains unused, while the roots supply an edge incident with $1$. Thus $I_3,O_2$ are cross-intersecting. Strong well-connectivity now supplies disjoint roots of the form $rp\in I_2$, $qs\in O_3$, where $p,q\in U_1$ are distinct. We have excluded the disjoint pairs in $I_i,O_i$ and in $I_3,O_2$.
		
		\noindent\textbf{Case 2a. There are vertex-disjoint roots $xp,qy$ or $yp,qx$, where $p,q\in U_1$.} By reversal followed by swapping $2,3$, the latter pair becomes $xq,py$. Thus we may assume that the roots are $xp,qy$. The restriction on pairs of opposite types implies that every $U_2\to U_1$ arc has head $q$ and every $U_1\to U_2$ arc has tail $p$. Cross-intersection of $I_3,O_2$, applied to $qy$, implies that every $U_3\to U_1$ arc has head $q$. Suppose $E_D(U_3\cup\{y\},U_2)=\emptyset$. Every vertex of $U_2$ receives from outside $U_2$ only from $x,p$, and every vertex of $U_3$ sends outside $U_3$ only to $x,y,q$. The good out-degree of $p$ and the good in-degree of $q$ in $U_1$ give $|U_2|\ge d$ and $|U_3|\ge d-1$ by Proposition~\ref{pro:exterior-degree}. Every vertex in $U_1\setminus\{q\}$ receives from outside $U_1$ only from $x,y$. Since $x$ has its good out-neighbours in $T_2$, Proposition~\ref{pro:exterior-degree} gives $|U_1|\ge d$. These inequalities contradict $|U_1|+|U_2|+|U_3|+2=n\le3d$. Take $e\in E_D(U_3\cup\{y\},U_2)$ and a fresh $f\in M$ avoiding its ends. With $xp,qy$ these arcs are balanced. If $e$ leaves $y$, it extends $qy$ to a path ending in $U_2$, while $xp$ and $f$ remain separate. Their contracted items witness $12,13,23$. If $e\in E(U_3,U_2)$, it is disjoint from $xp,qy$, and its item witnesses $23$ while the roots witness $13$, a contradiction.
		
		\noindent\textbf{Case 2b. The roots are $rp\in I_2$, $qs\in O_3$, where $r\in U_2$ and $s\in U_3$.} An arc in $E_{32}\setminus\{sr\}$ would complete the roots to a balanced three-arc system with a contracted edge incident with $1$. It leaves $x$ unused, so its support would be connected. Hence $e_{32}\le1$, and \eqref{eq:opening1} and $e_{23}\ge10$ give $e_{12},e_{31}\ge9$. The cross-intersecting families $O_2,I_3$ therefore have a common centre, by Proposition~\ref{pro:cross-centre}. The restrictions on disjoint root pairs of opposite types force $rp$ to meet every member of $O_2$ and $qs$ to meet every member of $I_3$, because $r,s$ are ordinary vertices. Consequently both roots would contain the common centre, a contradiction.
		
		\noindent\textbf{Case 2c. The roots are $rp$, $qs$, where $r=x$ or $s=x$, and the other is not $y$.} If $s=x$, reversal followed by swapping $2,3$ sends the roots to $xq,pr$, with $r$ now in $U_3$. Thus we may assume $r=x$ and $s\in U_3$. An arc from $U_3$ to $U_2$ would complete the two roots as in Case 2b, this time leaving $y$ unused, so there is no such arc. If both $w_3y$ with $w_3\in U_3$ and $yw_2$ with $w_2\in U_2$ existed, take a fresh arc $f\in M$ avoiding $w_3,s,w_2$. The five arcs $xp,qs,w_3y,yw_2,f$ are balanced. If $w_3=s$, they form the paths $xp,qsyw_2,f$, whose items witness all three support edges. Otherwise the path $w_3yw_2$ and the arc $f$ witness $23$, and the roots witness $13$. This again gives a forbidden system. Therefore $E_{32}$ is contained in one of the two stars $E_D(U_3,\{y\})$ and $E_D(\{y\},U_2)$, and $e_{32}\le(1-\kappa)d$. Every arc of $O_2$ has tail $p$. Indeed, an arc with another tail and head in $U_2$ forms a forbidden pair with $xp$, and an arc with another tail and head $y$ is excluded by Case 2a. Also, every arc of $I_3$ has head $q$ or tail $s$, since it otherwise forms a disjoint pair with $qs$ leaving $x$ unused. The exterior out-neighbours of $U_3\setminus\{s\}$ lie in $\{x,q\}$ with $y$ also allowed if $E_{32}$ has an arc into $y$. The exterior in-neighbours of $U_2$ lie in $\{x,p\}$ with $y$ also allowed if $E_{32}$ has an arc out of $y$. At most one of these two additional possibilities occurs. The good in-degree of $q$ and the good out-degree of $p$ in $U_1$ therefore give $|U_2|+|U_3|\ge2d-1$ by Proposition~\ref{pro:exterior-degree}. Since $n\le3d$ and $x,y$ lie outside the blocks, $|U_1|\le d-1$. It follows that each vertex of $U_1\setminus\{p\}$ has at least two exterior out-neighbours, all in $U_3\cup\{x\}$. Consequently $e_{13}\ge2(|U_1|-1)$, and at least three different tails occur in $E_D(U_1,U_3)$. Every arc of $I_3$ meets every arc of $E_D(U_1,U_3)$, or they would give a forbidden two-arc system leaving $x$ unused. If the latter family contains two disjoint arcs, then $e_{31}\le2$. Otherwise it is a star with at least three different tails and hence a common head in $U_3$. Every arc of $I_3$ must then leave that head, so $e_{31}\le(1-\kappa)d$. Using $e_{31}\le(1-\kappa)d$ and \eqref{eq:opening1}, we get $2(|U_1|-1) \le e_{13} = e_{31} + e_{32} - e_{23} \le 2(1-\kappa)d$, which contradicts $|U_1|\ge d-\eta n$.
		
		Thus the desired balanced path system exists, and Lemma~\ref{lem:completion} yields a Hamilton cycle.
	\end{proof}
	
	We have dealt with balanced partitions whose support graph has at most two connected components. It remains to consider a balanced partition whose support graph has no edges.
	
	\begin{lemma}\label{lem:three-diagonal}
		Let $D$ be a digraph described above with a balanced partition satisfying $\mathrm{Rect}(\kappa,\eta)$. Suppose that $S_i=T_i$ for all $i\in[3]$. Then $D$ contains a balanced path system with at most five arcs whose contracted support graph is connected. In particular, $D$ has a Hamilton cycle.
	\end{lemma}
	\begin{proof}
		Put $U_i=S_i=T_i$, and write $E_{ij}=E_D(U_i,U_j)$ and $e_{ij}=|E_{ij}|$. For each $i$ we have $|U_i|\ge d-\eta n$ and the internal in- and out-degrees of every vertex of $U_i$ are at least $\kappa d$. By regularity, \eqref{eq:opening1} still holds. Suppose no balanced path system of at most five arcs has connected contracted support. Since $|U_i|\ge d-\eta n\ge111$ for each $i$, Proposition~\ref{pro:ten-arcs} with $X=\emptyset$ gives a ten-arc matching $M$ between two blocks. After relabeling the blocks, we may assume $M \subseteq E(U_1,U_2)$. We first note that any arc of $E_{23}$ and any arc of $E_{31}$ must meet. Otherwise these arcs and a fresh arc of $M$ form a balanced three-arc system with all three support edges. If both families are nonempty, it follows that every arc of $E_{23}$ ends at the same vertex $c_0\in U_3$ and every arc of $E_{31}$ starts at $c_0$, since their only possible common endpoint lies in $U_3$. Since $D$ is strongly well-connected across $U_3$, we can choose disjoint arcs entering and leaving $U_3$ with distinct endpoints on $U_3$, and we refer to them as roots. If the remaining endpoint of the arc entering $U_3$ lies in $U_2$ and that of the arc leaving $U_3$ lies in $U_1$, they contradict the preceding observation. In the remaining cases we use the two arguments below.
		
		\smallskip
		
		\noindent\textbf{Case 1. The roots are $uz$ and $z'v$, where either $u,v\in U_1$ or $u,v\in U_2$.} By the symmetry above, we may assume that $u,v\in U_1$. Any arc $w w' \in E(U_2, U_1)$ with $w' \neq v$ can be combined with these roots and a fresh arc of $M$. If $w' = u$, then this arc extends the entering root; otherwise it is disjoint from both roots. Either way this is a balanced four-arc system whose support contains $13$, witnessed by $z'v$, and $12$, witnessed by the fresh arc. Thus all arcs of $E_{21}$ end at $v$.
		
		First suppose $e_{23}>0$. Since $z'v\in E_{31}$, the common vertex $c_0=z'$. Each vertex of $U_1\setminus\{v\}$ has exterior in-neighbours only in $\{c_0\}$, and each vertex of $U_2$ has exterior out-neighbours only in $\{v,c_0\}$. Proposition~\ref{pro:exterior-degree} applies using the internal out-degree of $c_0$ and the internal in-degree of $v$, respectively. Thus $|U_1|\ge d+1$ and $|U_2|\ge d$, giving $|U_3|\le d-1$. Each vertex in $U_3\setminus\{c_0\}$ needs at least two exterior out-neighbours, all in $U_2$. Recalling that the partition satisfying $\operatorname{Rect}(\kappa,\eta)$ and that every vertex of $U_2$ sends outside only to $v$ or $z$, there are $e_{23} \le d_D^-(z)-d_{D[U_3]}^-(z)\le (1-\kappa)d$ and $e_{21}\le d_D^-(v)-d_{D[U_1]}^-(v) \le (1-\kappa)d$. Then, by \eqref{eq:opening1}, we have $2(|U_3|-1)\le e_{32}=e_{23}-e_{12}+e_{21}\le2(1-\kappa)d-e_{12}<2(1-\kappa)d$, contrary to $|U_3|\ge d-\eta n$, $\eta\ll\kappa$ and $n\le3d$.
		
		Suppose instead $e_{23}=0$. Then $e_{21} = e_{12} + e_{32} \ge 10$. Every $U_2$ vertex sends outside only to $v$, so the internal in-degree of $v$ forces $|U_2|\ge d+1$. Every arc from $U_3$ to $U_1\setminus\{u,v\}$ must start at $z$. Otherwise such an arc together with $uz$, one arc of $E_{21}$ and a fresh arc of $M$ gives a vertex-disjoint balanced four-arc system with connected support. Now every vertex of $U_1\setminus\{u,v\}$ can receive from outside only from $z$, whose internal out-degree forces $|U_1|\ge d+1$. Consequently $|U_3|\le d-2$. Each vertex of $U_3\setminus\{z\}$ needs at least three exterior out-neighbours and has at most two in $U_1$, so it sends to $U_2$. We obtain $|U_3|-1\le e_{32}=e_{21}-e_{12}\le(1-\kappa)d-e_{12}$ again contradictory to $|U_3|\ge d-\eta n$.
		
		\smallskip
		
		\noindent\textbf{Case 2. The roots are $uz,z'v$, where $u\in U_1$ and $v\in U_2$.}
		All arcs of $E_{21}$ have tail $v$ or head $u$. Otherwise an arc avoiding both completes the roots to a balanced disjoint three-arc system. If $vw_1$ and $w_2u$ both exist with $w_1\in U_1\setminus\{u\}$ and $w_2\in U_2\setminus\{v\}$, take a fresh arc of $M$. The five arcs form the disjoint paths $w_2uz$, $z'vw_1$ and the fresh arc. They are balanced, and their contracted items witness the three support edges $23,13,12$. Therefore $E_{21}$ is a single star, centred at the head $u$ or at the tail $v$, with the empty family allowed. In particular, $e_{21}\le(1-\kappa)d$.
		
		Since Case 1 has been excluded, every $E_{23}$ arc whose tail is not $v$ must end at $z'$, or it would give same-block roots with $z'v$. Likewise any $E_{31}$ arc whose head is not $u$ must start at $z$. Thus each vertex in $U_2\setminus\{v\}$ sends outside only to $u,z'$, and each in $U_1\setminus\{u\}$ receives from outside only from $v,z$. The internal in-degree of $z'$ and out-degree of $z$ give $|U_2|,|U_1|\ge d$ by Proposition~\ref{pro:exterior-degree}. If $E_{21}$ is centred at $u$, then $U_1\setminus\{u\}$ can receive from outside only from $z$, so $|U_1|\ge d+1$. If $E_{21}$ is centred at $v$, then $U_2\setminus\{v\}$ can send outside only to $z'$, so $|U_2|\ge d+1$. In either case $|U_3|\le d-1$.
		
		If either $E_{23}$ or $E_{31}$ is empty, the symmetry above lets us assume $E_{23}=\emptyset$. Indeed, the reversed roots are $vz',zu$, which have the same form after exchanging $U_1,U_2$.
		If $e_{23}=0$, each vertex of $U_3\setminus\{z\}$ has at least two exterior out-neighbours and at most one in $U_1$. Then, by $e_{21}\le(1-\kappa)d$ and \eqref{eq:opening1}, there is $|U_3|-1\le e_{32}=e_{21}-e_{12}\le (1-\kappa)d-e_{12}$, a contradiction. Otherwise $e_{23},e_{31}>0$ and both families use the same vertex $c_0\in U_3$, so $e_{31}\le(1-\kappa)d$. Every vertex of $U_3\setminus\{c_0\}$ has at least two exterior in-neighbours, all in $U_1$. Therefore $2(|U_3|-1)\le e_{13}=e_{31}+e_{21}-e_{12} \le 2(1-\kappa)d-e_{12}$, again impossible since $|U_3|\ge d-\eta n$.
		
		The contradiction yields the required path system, and Lemma~\ref{lem:completion} gives a Hamilton cycle.
	\end{proof}

	\begin{theorem}\label{thm:balanced}
		Let $D$ be a digraph described above with a balanced partition satisfying $\mathrm{Rect}(\kappa,\eta)$. Then $D$ has a Hamilton cycle.
	\end{theorem}
	\begin{proof}
		If the support graph is connected, apply Lemma~\ref{lem:completion} with the empty path system. Otherwise, it has an isolated index, rename it $1$. Balance gives $|W_{23}|=|W_{32}|=k$. For $k\ge2$, $k=1$, and $k=0$, use Lemma~\ref{lem:opening}, Lemma~\ref{lem:general-single-pair}, and Lemma~\ref{lem:three-diagonal}, respectively. In each case, a balanced path system of at most five arcs has a connected contracted support graph, and Lemma~\ref{lem:completion} gives a Hamilton cycle.
	\end{proof}
	
	\subsection{Unbalanced partition}
	We now consider unbalanced partitions. We first construct a family of resources in the original digraph $D$ and use Hall's theorem to select a path system with the required divergence. The following matching estimate, due to Lo, Patel and Y{\i}ld{\i}z~\cite[Lemma 7.8]{LPY2025}, will be used with three rows and three columns.
	
\begin{lemma}[\cite{LPY2025}]\label{lem:LPY}
Let $D$ be a digraph, $d\in\mathbb{N}$, and $\mathcal{P}=\{V_{ij}:i,j\in[3]\}$ be a partition of $V(D)$. Let $\theta\in(0,1)$ with $\theta d\geq 2$. For all $i,j\in[3]$ and $v\in V(D)$, let $X^{+}_{ij}=\{v\in V(D):d^{+}_{D_{ij}}(v)\geq\theta d\}$ and define $X^{-}_{ij}$ similarly. Then there exists a matching $M_{ij}$ of $D_{ij}$ for all $i,j\in[3]$ such that

$(1)$ $\displaystyle e(D_{ij})\leq\sum_{x^{+}\in X^{+}_{ij}}d^{+}_{D_{ij}}(x^{+})+\sum_{x^{-}\in X^{-}_{ij}}d^{-}_{D_{ij}}(x^{-})+(54\theta d)|M_{ij}|+50 \cdot 3^{10}\theta d$;

$(2)$ for all $uv\in M_{ij}$, $u\notin X^{+}_{ij}$ and $v\notin X^{-}_{ij}$;

$(3)$ $\bigcup_{i,j\in[3]}M_{ij}$ is a genuine matching.
\end{lemma}
	
The protection and coordinate-reassignment arguments presented later rely crucially on this estimate.
	\begin{theorem}[Hall, \cite{Hall1935}]\label{thm:hall}
		Let $G=(X,Y,E)$ be a finite bipartite graph. Then $G$ contains a matching that saturates $X$ if and only if $|N(S)|\ge |S|$ for every subset $S\subseteq X$, where $N(S)$ denotes the neighborhood of $S$ in $Y$.
	\end{theorem}
	Let $D$ admit a $\operatorname{Rect}(\kappa,\eta)$-partition. Put $C=50\cdot 3^{10}$, $\theta=\eta^{1/3}$ and $\beta=54\theta$, with $\eta$ small enough that $\beta,C\theta\ll\kappa$ and $n$ large enough that $\theta d\ge2$. Start with a copy of the bad-arc subgraph of $D$. Draw $i\to j$ on $[3]$ whenever a bad arc from $S_i$ to $T_j$ remains in this copy. As long as the auxiliary digraph contains a directed cycle, delete one bad arc of each type on that cycle from the copy and update the auxiliary digraph. Each deletion of a circulation preserves the bad-arc balance at every index $i$. Let $F$ be the remaining bad-arc subgraph on $V(D)$ and $F_{ij}$ its spanning subdigraph consisting of the arcs from $S_i$ to $T_j$.
	
	We first bound the number of arcs in $F$. Consider the digraph $T$ on $\{1,2,3\}$ with an arc $i\to j$ if and only if $e(F_{ij})>0$. We call $T$ the \textbf{type digraph} of $F$. By construction, $T$ is acyclic and \eqref{eq:flux} still holds with $e_F$ in place of $e_D$. Assign arc weights by $w(i\to j)=e(F_{ij})/d$ whenever $e(F_{ij})>0$. By \eqref{eq:flux}, at each vertex $i$ of $T$ the total outgoing weight minus the total incoming weight is $h_i$. Since $T$ is acyclic, the weights decompose into directed paths from net-outflow vertices to net-inflow vertices, of total weight $H$, each of length at most two. Indeed, in the digraph of positive weights, take a path from a non-isolated source to a sink and subtract the minimum weight along the path from each of its arcs. This reduces the total positive imbalance by the weight subtracted, keeps the source imbalance nonnegative and the sink imbalance nonpositive, and leaves all other imbalances unchanged. Repeating this step proves the assertion. In particular,
	\begin{equation}\label{eq:acyclic}
		e(F)\le 2dH.
	\end{equation}
	The same argument shows that $F$ has no arcs when $H=0$. Apply Lemma~\ref{lem:LPY} to $F$ with the original row and column partition $V_{ij}=W_{ij}$, and define the sets $X_{ij}^{\pm}$ by degrees in $F_{ij}$. In particular, every vertex in $X_{ij}^{\pm}$ has at least $\theta d$ neighbours in the relevant direction in $F_{ij}$. Introduce two directional symbols $v^{+},v^{-}$ for each $v\in V(D)$. We also call these symbols directional copies. For $i\ne j$ we define the following resources $R$ with $\operatorname{type}(R)=ij$.
	\begin{enumerate}[label=(\roman*)]
		\item a high-out role $(v^+,j)$ for $v\in X_{ij}^{+}$, using $v^+$;
		\item a high-in role $(i,v^-)$ for $v\in X_{ij}^{-}$, using $v^-$;
		\item a matching arc $uv\in M_{ij}$, represented by $(u^+,v^-)$ and using both symbols.
	\end{enumerate}
	Hence the first index of a resource using an outgoing symbol $v^{+}$ is always $\row(v)$, and the last index of a resource using an incoming symbol $v^{-}$ is always $\col(v)$. Give a high-out or high-in role at $v$ weight $d_{F_{ij}}^{\pm}(v)/d$, and give a matching resource weight $\beta$. For a directional symbol $v^{\pm}$, let $\ell(v^{\pm})$ be the total weight of resources using $v^{\pm}$. The high-degree roles using a fixed directional symbol count disjoint sets of arcs, and at most one matching resource uses that symbol, so $\ell(v^\pm)\le b_D^\pm(v)/d+\beta\le1-\kappa+\beta<1$. By Lemma~\ref{lem:LPY}(1), the total resource weight $w_{ij}^{0}$ of each type satisfies $w_{ij}^{0}\ge\frac{e(F_{ij})}d-C\theta$.
	
	\begin{lemma}\label{lem:round}
		Let $\mathcal R$ be any subfamily of the resources above, with arbitrary nonnegative weights, such that the total weight on any directional copy is at most one. Let $w_{ij}$ be the total weight in $\mathcal R$ of resources of bipartite type $ij$. Choose nonnegative numbers $l_{ij}$, defined for all $i\neq j$, with $l_{ij}=0$ whenever $ij\notin E(T)$, and set $g_i=\sum_{j\ne i}l_{ij}-\sum_{j\ne i}l_{ji}\in\mathbb Z, H'=\sum_i\max\{g_i,0\}$. If $\Omega:=\sum_{i\neq j}\max\{l_{ij}-w_{ij},0\}<1$, then there is a collection $\mathcal S\subseteq\mathcal R$ of at most $2H'$ resources such that every directional copy occurs at most once and $\sum_{j\neq i}|\{R\in\mathcal S:\operatorname{type}(R)=ij\}|-\sum_{j\neq i}|\{R\in\mathcal S:\operatorname{type}(R)=ji\}|=g_i$ for every $i\in[3]$.
	\end{lemma}
	\begin{proof}
		For each type $ij$, set $b_{ij}=\min\{l_{ij},w_{ij}\}$ and $\Omega_{ij}=l_{ij}-b_{ij}$. If $w_{ij}>0$, multiply the weight of every resource of this type by $b_{ij}/w_{ij}$, otherwise leave all weights of this type at zero. Then $\sum_{i\neq j}\Omega_{ij}=\Omega<1$, and each directional copy still carries total weight at most one. Set $m=1+\lceil\sum_{i\neq j}l_{ij}\rceil$ and choose pairwise disjoint auxiliary sets $A_i,B_i$ with $|A_i|=m+\max\{g_i,0\}, |B_i|=m+\max\{-g_i,0\}$ for $i\in[3]$. Construct a bipartite graph $\Gamma$ whose left side consists of $A_1,A_2,A_3$ together with a new vertex $x_L$ for every directional copy $x$, and whose right side consists of $B_1,B_2,B_3$ together with $x_R$ for every directional copy $x$. The two sides have equal size since $\sum_i g_i=0$. The edge set is the union of the following five families and no others.
		\begin{enumerate}
			\item[(E1)] all edges between $A_i$ and $B_i$;
			\item[(E2)] the edge $x_Lx_R$, for every $x\in\{v^+,v^-:v\in V(D)\}$;
			\item[(E3)] all edges between $A_{\operatorname{row}(v)}$ and $p_R$, for each outgoing copy $p=v^+$;
			\item[(E4)] all edges between $q_L$ and $B_{\operatorname{col}(v)}$, for each incoming copy $q=v^-$;
			\item[(E5)] resource edges for each resource of positive reduced weight in $\mathcal R$. A resource $(p,j)$ contributes all edges between $p_L$ and $B_j$, a resource $(i,q)$ contributes all edges between $A_i$ and $q_R$, and a resource $(p,q)$ contributes the single edge $p_Lq_R$.
		\end{enumerate}
		To verify Hall's condition, temporarily add every edge between $A_i$ and $B_j$ whenever $i\ne j$ and $\Omega_{ij}>0$, and assign weights to the edges of this enlarged graph, adding contributions to the same edge. Let $\lambda>0$ be the reduced weight of an individual resource of type $ij$. For a resource $(p,j)$, put $\lambda/|A_i|$ on each edge from $A_i$ to $p_R$ and $\lambda/|B_j|$ on each edge from $p_L$ to $B_j$. For a resource $(i,q)$, put $\lambda/|A_i|$ on each edge from $A_i$ to $q_R$ and $\lambda/|B_j|$ on each edge from $q_L$ to $B_j$. For a resource $(p,q)$, put $\lambda/|A_i|$ on each edge from $A_i$ to $p_R$, weight $\lambda$ on $p_Lq_R$, and $\lambda/|B_j|$ on each edge from $q_L$ to $B_j$. Each temporary edge between $A_i$ and $B_j$ receives weight $\Omega_{ij}/(|A_i||B_j|)$, so the total weight of all temporary edges is $\Omega$. Let $L(x)$ be the total reduced resource weight on copy $x$, and give $x_Lx_R$ weight $1-L(x)$; then every vertex $x_L,x_R$ has weighted degree exactly $1$. Put $z_i:=|A_i|-\sum_{j\ne i}l_{ij}$. Since $|A_i|-|B_i|=g_i=\sum_{j\ne i}l_{ij}-\sum_{j\ne i}l_{ji}$, we also have $z_i=|B_i|-\sum_{j\ne i}l_{ji}$. We claim $z_i\ge 1$. If $g_i\ge 0$, then $|A_i|=m+g_i$ and $z_i=m+g_i-\sum_{j\neq i}l_{ij}=m-\sum_{j\neq i}l_{ji}$; if $g_i<0$, then $|A_i|=m$ and $z_i=m-\sum_{j\neq i}l_{ij}$. In either case $z_i\ge m-\max\Bigl\{\sum_{j\neq i}l_{ij},\ \sum_{j\neq i}l_{ji}\Bigr\} \ge m-\sum_{i\neq j}l_{ij}\ge 1$, since $m=1+\lceil\sum_{i\neq j}l_{ij}\rceil$. Give each edge between $A_i$ and $B_i$ weight $z_i/(|A_i||B_i|)$. Then every vertex of $A_i$ has weighted degree $(\sum_{j\neq i}l_{ij}+z_i)/|A_i|=1$, and every vertex of $B_i$ has weighted degree $(\sum_{j\neq i}l_{ji}+z_i)/|B_i|=1$. Delete all temporary edges. For any subset $X$ of the left side, the total remaining weight incident with $X$ is at least $|X|-\Omega$, while every right vertex has weighted degree at most $1$. Hence $|N_\Gamma(X)|\ge |X|-\Omega>|X|-1$. As cardinalities are integers, $|N_\Gamma(X)|\ge |X|$. By Theorem~\ref{thm:hall}, $\Gamma$ admits a perfect matching $M$.
		
		Now extract resources from $M$. For an outgoing copy $p=v^+$, the vertex $p_R$ has neighborhood $\{p_L\}\cup A_{\operatorname{row}(v)}$. If $p_Lp_R\in M$, the copy is idle; otherwise $p_R$ is matched to some vertex in $A_{\operatorname{row}(v)}$, and if $p_L$ is matched to some vertex in $B_j$ we obtain the resource $(p,j)$, while if $p_L$ is matched to some $q_R$ with $q$ an incoming copy we obtain the resource $(p,q)$. For an incoming copy $q=v^-$, the vertex $q_L$ has neighborhood $\{q_R\}\cup B_{\operatorname{col}(v)}$. If $q_Lq_R\in M$, the copy is idle; otherwise $q_L$ is matched to some vertex in $B_{\operatorname{col}(v)}$, and if $q_R$ is matched to some vertex in $A_i$ we obtain the resource $(i,q)$, while if $q_R$ is matched to some $p_L$ the resource $(p,q)$ has already been recorded. Let $\mathcal S$ be the set of resources thus extracted. By (E5), every extracted resource lies in $\mathcal R$, and each directional copy occurs in at most one selected resource, since if $x_Lx_R\in M$ the copy remains idle and otherwise $x$ participates in exactly one selected resource. Let $f_i$ be the number of edges of $M$ between $A_i$ and $B_i$. Each selected resource of type $ij$ accounts for exactly one matching edge incident with $A_i$ and one incident with $B_j$, and these account for all matching edges meeting the auxiliary sets outside (E1). Thus exactly $|A_i|-f_i$ resources start at index $i$ and $|B_i|-f_i$ end there, whose difference is $g_i$, proving $\sum_{j\neq i}|\{R\in\mathcal S:\operatorname{type}(R)=ij\}|-\sum_{j\neq i}|\{R\in\mathcal S:\operatorname{type}(R)=ji\}|=g_i$. Finally, since $T$ is acyclic, its three vertices admit a topological ordering $a,b,c$, so the only possible resource types are $ab$, $ac$, and $bc$. The number of resources starting at $a$ equals $g_a$ (as $a$ has no incoming arcs), so the combined number of resources of types $ab$ and $ac$ is $g_a$; similarly, the number of resources ending at $c$ equals $-g_c$ (as $c$ has no outgoing arcs), so the combined number of resources of types $ac$ and $bc$ is $-g_c$. Let $\#(xy)=|\{R\in\mathcal S:\operatorname{type}(R)=xy\}|$. Therefore, $|\mathcal S|=\#(ab)+\#(ac)+\#(bc)=g_a-g_c-\#(ac)\le g_a-g_c\le 2H'$, where the last inequality uses $g_a\le H'$ and $-g_c\le H'$.
	\end{proof}
	
	Take $l_{ij}=e(F_{ij})/d$ in Lemma~\ref{lem:round}. Then identity \eqref{eq:flux} gives $g_i=h_i$ and $H'=H$. Consequently, whenever $\Omega=\sum_{i\ne j}\max\{e(F_{ij})/d-w_{ij},0\}<1$, there is a selection $\mathcal{S}\subseteq\mathcal{R}$ of at most $2H$ resources, each directional copy used at most once, whose type divergence is exactly $h_i$. When embedding a collection of resources as a directed path system in $D$, a vertex that is neither prescribed by a selected resource nor used in an earlier choice is called a \emph{fresh vertex}. We realize each high-degree role by choosing a \emph{fresh neighbour} in the required direction. A set $F_0\subseteq V(D)$ is said to be \emph{forbidden for fresh neighbours} if the prescribed vertices of the selected resources are allowed to belong to $F_0$, but fresh neighbours must be chosen outside $F_0$.

	\begin{lemma}\label{lem:realization}
		Let $\mathcal R$ consist of $L$ resources, with every directional copy occurring at most once, and let $F_0\subseteq V(D)$. If $\theta d>2L+|F_0|+2$, then $\mathcal{R}$ can be realized as a path system $\mathcal Q$ with exactly $L$ arcs and the same number of arcs of each type as $\mathcal{R}$. Every additional vertex chosen to realize a high-degree role is fresh and lies outside $F_0$. The prescribed resource vertices may belong to $F_0$.
	\end{lemma}
	\begin{proof}
		Suppose $m$ of the $L$ resources are matching arcs. Let $V^*$ consist of their endpoints and all prescribed vertices of the other $L-m$ resources. Then $|V^*|\le L+m$. Start with those $m$ matching arcs, whose vertex sets are pairwise disjoint. If $m=L$, these arcs already suffice. Now realize the high-degree roles one by one, choosing each new endpoint outside $V^*\cup F_0$ and outside all previously chosen new endpoints. Before any such choice, at most $L+m+|F_0|+(L-m-1)=2L+|F_0|-1$ vertices are excluded. The relevant neighborhood in $F_{ij}$ has size at least $\theta d$, so the choice is possible by the lemma's hypothesis $\theta d>2L+|F_0|+2$. It remains to verify the structure of the resulting subdigraph. Since every directional copy occurs at most once, each prescribed vertex has in-degree and out-degree at most one in the resulting subdigraph. Every new endpoint is incident with exactly one selected arc. A directed cycle would therefore have to lie entirely within $V^*$, but the only selected arcs with both endpoints in $V^*$ are the original matching arcs, whose endpoints are pairwise disjoint. Such a cycle is impossible. Hence the resulting components are vertex-disjoint directed paths, and each resource contributes exactly one arc of its prescribed type.
	\end{proof}
	
	When contracting the path system, it is sometimes necessary to ensure that certain vertices are not used. For the integral selection of resources, we wish to guarantee that some vertices are not utilized by it. A vertex $v$ is called a \emph{fully protected vertex} if both of its copies are deleted and $v$ is forbidden to serve as a fresh neighbour. Denote by $B(v)$ the weight contributed by the deletion of $v$. Note that $B(v)\le \frac{b_D^+(v)+b_D^-(v)}{d}+2\beta$. Let $i\in[3]$ be an index such that $i$ is isolated in the support graph of a given partition of $V(D)\setminus \mathrm{Ex}$, where $\mathrm{Ex}\subseteq V(D)$ is the exception set of this partition. A vertex $v$ is called a \emph{half-protected vertex at index $i$} if either
	\begin{itemize}
		\item $v\in \mathrm{Ex}\cap W_{ij}$ with $j\neq i$, in which case we delete all resources using $v^+$, all matching resources incident with $v$, and all high-in resources at $v$ whose source row is $i$; or
		\item $v\in \mathrm{Ex}\cap W_{ji}$ with $j\neq i$, in which case we delete all resources using $v^-$, its incident matching resources, and its high-out resources targeted at column $i$.
	\end{itemize}
	Denote by $B_i^\pm(v)$ the weight contributed by the deletion of $v$. Note that $B_i^\pm(v)\le \frac{b_D^\pm(v)+d_D^\mp(v,S_i)}{d}+2\beta$.
	
	\begin{lemma}\label{lem:protected}
		Let $D$ be a strongly well-connected $d$-regular digraph on $n\leq 3d$ vertices admitting a partition that satisfies $\operatorname{Rect}(\kappa,\eta)$, with exceptional set $Ex$. Let $V_P$ be a bounded-size set of fully protected vertices and let $V_H$ be a bounded-size collection of half-protection requests. For every request $(i,v,\sigma)\in V_H$, assume that $S_i\setminus Ex=T_i\setminus Ex$ and that $v$ satisfies the corresponding half-protection conditions defined above. If $3C\theta+\sum_{v\in V_P}B(v) +\sum_{(i,v,\sigma)\in V_H}B_i^{\sigma}(v)< 1$, then, for sufficiently small $\eta$ and sufficiently large $n$, there exists a balanced path system with at most $2H$ arcs leaving every vertex in $V_P$ untouched and keeping each index specified in $V_H$ non-isolated in the contracted support graph.
	\end{lemma}
	\begin{proof}
		Delete the resources specified by all requests. In the acyclic digraph $T$, there are at most three types. Write $|V_P| = p_0$. By $w_{ij}^{0}\ge\frac{e(F_{ij})}d-C\theta$, the initial sum of positive deficits from the targets $e(F_{ij})/d$ is at most $3C\theta$. Resource deletions increase that sum by at most their total weight, which is at most $3C\theta+\sum_{v\in V_P}B(v) +\sum_{(i,v,\sigma)\in V_H}B_i^{\sigma}(v)< 1$. Overlapping deletions are counted only once in the actual loss. Thus the surviving resources satisfy $\sum_{i \neq j} \max\{e(F_{ij})/d - w_{ij}, 0\} < 1$. Apply Lemma~\ref{lem:round}, and then Lemma~\ref{lem:realization} with $F_0 = \mathrm{Ex} \cup V_P$. Here $L \le 2H \le 4\eta n$ and $|F_0| \le \eta n + p_0$, whereas $\theta d \ge \eta^{1/3} n/3>9\eta n+p_0+2$. Every selected arc is bad. Let $\mathcal{S}$ be the set of selected resources. Each resource in $\mathcal S$ contributes one arc of its type to $\mathcal Q$. From $\sum_{j \neq i} \bigl|\{R \in \mathcal{S} : \operatorname{type}(R) = ij\}\bigr| - \sum_{j \neq i} \bigl|\{R \in \mathcal{S} : \operatorname{type}(R) = ji\}\bigr| = g_i=h_i$ and Lemma~\ref{lem:balanceidentity3}, it follows that $\mathcal{Q}$ is balanced. No vertex in $V_P$ is used, either in a resource or as a new endpoint. Consider a request $(i, v, +)$, with $v \in \mathrm{Ex} \cap W_{ij}$ and $j \neq i$. If $v$ is unused, its coordinates remain $(i, j)$. Otherwise it can occur only as a high-in role whose first index is different from $i$. Its component is exactly $zv$, where $z \notin \mathrm{Ex}$ is a new endpoint and $\operatorname{row}(z) \neq i$.
		Since $S_i \setminus \mathrm{Ex} = T_i \setminus \mathrm{Ex}$, we also have $\operatorname{col}(z) \neq i$. The contracted item has row $\operatorname{row}(v) = i$ and column $\operatorname{col}(z) \neq i$.
		For a request $(i, v, -)$, the only possible nontrivial component containing $v$ is $vz$, where $z \notin \mathrm{Ex}$ and $\operatorname{col}(z) \neq i$. Typical isolation implies $\operatorname{row}(z) \neq i$, so its contracted item has column $i$ and row different from $i$. These conclusions also hold if further requests force $v$ to remain unused.
	\end{proof}
	
	We now address the unbalanced case in which some index is genuinely diagonal. We first show how to use a large matching to balance the partition and connect the support graph.
	
	\begin{lemma}\label{lem:direct}
		Fix a constant $0<\kappa\le1/4$ and an integer $H_0\ge1$, and let $0<1/n\ll\eta\ll\kappa,1/H_0$. Let $D$ be a strongly well-connected $d$-regular digraph on $n\le 3d$ vertices that admits a partition satisfying $\operatorname{Rect}(\kappa,\eta)$ with $S_1=T_1=U_1$ and $(h_1,h_2,h_3)=(0,h,-h)$, where $1\le h\le H_0$. If $E_D(S_2,T_3)$ contains a genuine matching $M$ of size $K=10H_0+100$, then $D$ has a Hamilton cycle.
	\end{lemma}
	\begin{proof}
		Set $U_2=W_{22}$, $U_3=W_{33}$, $X=W_{23}$, and $Y=W_{32}$, so that $|X|-|Y|=h$. By strong well-connectivity, there exist vertex-disjoint arcs $rp$ and $qs$ with $p,q\in U_1$ and $r,s\notin U_1$. Call $rp,qs$ the original root arcs. Put $\sigma=\mathbf{1}_{r\in S_2}-\mathbf{1}_{s\in T_2}\in\{-1,0,1\}$ and $h'=h-\sigma\ge0$. The divergence of the two root arcs is $(0,\sigma,-\sigma)$.
		
		Suppose first that there exists a vertex $w\in(X\cup Y)\setminus\{r,s\}$. Choose $h'$ arcs of $M$ avoiding $p,q,r,s,w$, which is possible since $K>H_0+6$. Together with the two roots, these arcs form a balanced path system. The contracted items of the roots give an edge incident with index $1$ in the support graph, while the untouched vertex $w$ gives the edge $23$. Thus the contracted support graph is connected, and Lemma~\ref{lem:completion} yields a Hamilton cycle. We may therefore assume that $X\cup Y\subseteq\{r,s\}$. Since $|X|-|Y|=h>0$, either $h=2$, $|X|=2$ and $Y=\emptyset$, or $h=1$, $|X|=1$ and $Y=\emptyset$.
		
		If $h'>0$, choose $h'$ arcs of $M$ avoiding $p,q,r,s$ and all vertices of $X\cup Y$. These arcs belong to $E_D(U_2,U_3)$. Together with the two roots, they form a balanced path system whose contracted support graph contains the edge $23$ and an edge incident with index $1$. Again, Lemma~~\ref{lem:completion} applies.
		
		If $h'=0$, there is $h=\sigma=1$, $X=\{x\}$ and $Y=\emptyset$. Moreover, $r\in S_2$, $s\in T_3$, and either $r=x$ or $s=x$. By reversing all arcs, transposing the row and column coordinates, and interchanging indices $2$ and $3$ if necessary, we may assume that the two roots are $xp$ and $qs$, where $p,q\in U_1$ and $s\in U_3$.
		
		Suppose, for a contradiction, that there is no balanced path system with at most $10\eta n$ arcs whose contracted support graph is connected. Since $X=\{x\}$ and $Y=\emptyset$, all but at most one arc of $M$ belong to $E_D(U_2,U_3)$. In what follows, every additional arc chosen from $M$ is taken in $E_D(U_2,U_3)$ and avoids all previously specified vertices. The size of $M$ guarantees that such a choice is always possible. First, we claim that $E_D(U_3,U_2)=\emptyset$. Otherwise, take an arc $uv\in E_D(U_3,U_2)$ and choose an arc $ab\in M$ avoiding $x,p,q,s,u,v$. The four arcs $xp, qs, uv, ab$ form a path system: if $u=s$, then $uv$ extend the path $qs$, and otherwise the four arcs are vertex-disjoint. Their types are $21$, $13$, $32$ and $23$, respectively, so their total divergence is $(0,1,-1)$. Hence the path system is balanced by Lemma~\ref{lem:balanceidentity3}. Moreover, the contracted items of $xp$ and $ab$ witness the support edges $13$ and $23$, respectively. Thus the contracted support graph is connected, a contradiction.
		
		Next, we show that $E_D(U_2,U_1)\subseteq E_D(U_2,\{q\}), E_D(U_1,U_2)\subseteq E_D(\{p\},U_2)$ and $E_D(U_3,U_1)\subseteq E_D(U_3,\{q\})\cup E_D(\{s\},U_1)$. To prove $E_D(U_2,U_1)\subseteq E_D(U_2,\{q\})$, suppose that there is an arc $rp'\in E_D(U_2,U_1)$ with $p'\ne q$. Then $rp'$ and $qs$ are vertex-disjoint arcs of types $21$ and $13$, respectively, and hence form a balanced path system. Their contracted items witness edges incident with index $1$, while the untouched vertex $x$ witnesses the edge $23$. This contradicts our assumption. To prove $E_D(U_1,U_2)\subseteq E_D(\{p\},U_2)$, suppose that there is an arc $q't\in E_D(U_1,U_2)$ with $q'\ne p$. Choose an arc $ab\in M$ avoiding $x,p,q',t$. The three arcs $xp$, $q't$ and $ab$ are vertex-disjoint and have types $21$, $12$ and $23$, respectively. Their total divergence is $(0,1,-1)$, so they form a balanced path system. The contracted items of $xp$ and $ab$ witness the support edges $13$ and $23$, respectively, again a contradiction. Finally, to prove $E_D(U_3,U_1)\subseteq E_D(U_3,\{q\})\cup E_D(\{s\},U_1)$, suppose that there is an arc $rp'\in E_D(U_3,U_1)$ with $r\ne s$ and $p'\ne q$. Choose an arc $ab\in M$ avoiding $r,p',q,s,x$. The three arcs $rp'$, $qs$ and $ab$ are vertex-disjoint and have types $31$, $13$ and $23$, respectively. They therefore form a balanced path system. The contracted items of the first two arcs witness the support edge $13$, while the untouched vertex $x$ witnesses the edge $23$. This is again a contradiction.
		
		By $E_D(U_3,U_2)=\emptyset$ and $E_D(U_1,U_2)\subseteq E_D(\{p\},U_2)$, every vertex of $U_2$ has all its in-neighbours outside $U_2$ in $\{x,p\}$. Since $p$ has at least $\kappa d$ out-neighbours in $U_1$, Proposition~\ref{pro:exterior-degree} gives $|U_2|\ge d$. Similarly, by $E_D(U_2,U_1)\subseteq E_D(U_2,\{q\})$ and $E_D(U_3,U_1)\subseteq E_D(U_3,\{q\})\cup E_D(\{s\},U_1)$, every vertex of $U_1\setminus\{q\}$ has all its in-neighbours outside $U_1$ in $\{x,s\}$. Since $s\in U_3\subseteq S_3$ and $T_3=U_3\cup\{x\}$, we have $d_D^+(s,U_3)\ge\kappa d-1>4$. Thus Proposition~\ref{pro:exterior-degree} gives $|U_1|\ge d$. Finally, by $E_D(U_3,U_2)=\emptyset$ and $E_D(U_3,U_1)\subseteq E_D(U_3,\{q\})\cup E_D(\{s\},U_1)$, every vertex of $U_3\setminus\{s\}$ has all its out-neighbours outside $U_3$ in $\{x,q\}$. Since $q$ has at least $\kappa d$ in-neighbours in $U_1$, Proposition~\ref{pro:exterior-degree} gives $|U_3|\ge d$. Consequently, $n=|U_1|+|U_2|+|U_3|+1\ge3d+1$, contrary to $n\le3d$. Hence there is a balanced path system whose contracted support graph is connected, and Lemma~\ref{lem:completion} completes the proof.
	\end{proof}
	We next distinguish two cases according to the size of $h$.
	\begin{lemma}\label{lem:bounded}
		For any given constant $0<\kappa\le1/4$ and integer $H_0\ge1$, the following holds for $0<1/n\ll\eta\ll\kappa,1/H_0$. Let $D$ be a strongly well-connected $d$-regular digraph on $n\le 3d$ vertices that admits a partition satisfying $\operatorname{Rect}(\kappa,\eta)$ with $S_1=T_1=U_1$ and $(h_1,h_2,h_3)=(0,h,-h)$ for some integer $1\le h\le H_0$. Then $D$ contains a Hamilton cycle.
	\end{lemma}
	\begin{proof}
		Let $K=10H_0+100$, $L=K+H_0$, and fix $\alpha$ with $0<\alpha\le\min\{\kappa/100,\,1/(1000L)\}$. Choose $\eta\ll\alpha$ and then $n$ so large that $10H_0+10<\alpha d$ and $10H_0+10<\eta n$. All subsequent modifications are coordinate changes in $D$ (not contractions) until an explicit matching is selected. Hence regularity and strong well-connectivity are preserved.
		
		\smallskip
		
		\textbf{Step 1: Coordinate changes with a degree guarantee.}
		While $h>0$, perform any available move from the list below, evaluating all degrees with respect to the current partition. Stop if no move is available.
		\begin{enumerate}[label=(\roman*),nosep]
			\item A vertex $v\in S_2$ with $d_D^+(v,W_{23})\ge2\alpha d$ changes its row from $2$ to $3$; a vertex $v\in T_3$ with $d_D^-(v,W_{23})\ge2\alpha d$ changes its column from $3$ to $2$.
			\item A vertex $v\in W_{23}$ with $d_D^+(v,U_1),d_D^-(v,U_1)\ge2\alpha d$ changes both coordinates to $1$.
			\item A vertex $v\in U_1$ with $d_D^-(v,S_2),d_D^+(v,T_3)\ge2\alpha d$ changes its coordinates to $(3,2)$.
		\end{enumerate}
		A single-coordinate change of type $ij$ (altering a row from $i$ to $j$ or a column from $j$ to $i$) modifies $\mathbf h$ by $-\mathbf e_i+\mathbf e_j$. The double changes in (ii) and (iii) alter $\mathbf h$ by $(0,-1,1)$. Move (i) does not affect membership in the first row or column, while (ii)–(iii) move vertices into or out of the common diagonal class. Hence each operation reduces $h$ by one and preserves $S_1=T_1$, at most $H_0$ such operations occur.
		
		The estimates below apply to every coordinate change in this proof, including those in Step~3. Step~1 alters at most $H_0$ vertices and Step~3 at most $2H_0$ more, so at most $3H_0$ vertices change coordinates, with each row or column affected at most $3H_0$ times. Adding all changed vertices to the original exceptional set yields an enlarged exceptional set of size at most $\eta n+3H_0<2\eta n$. Row and column sizes then differ from $d$ by at most $\eta n+3H_0<2\eta n$. An unchanged typical direction has at least $d-\eta n-3H_0\ge d-2\eta n$ row–column good neighbours; a reassigned one retains at least $2\alpha d-3H_0\ge\alpha d$ neighbours in its destination class; an unaltered direction has at least $\kappa d-3H_0\ge\alpha d$. Consequently every partition used below satisfies $\operatorname{Rect}(\alpha,2\eta)$, and the choices of $\eta,n$ guarantee the hypotheses of all subsequent lemmas with these parameters.
		
		If $h$ reaches zero, Theorem~\ref{thm:balanced} applies to the new original partition of $D$. Otherwise, rename the positive residual imbalance $h$ and assume no move is available. In this proof write $F_{ij}=D[S_i,T_j]$ for all $i,j\in[3]$, using all arcs of the current type. By (i), there is $\Delta^0(F_{23})<2\alpha d$. For the two legs $F_{21}$ and $F_{13}$, call a vertex high if its relevant directional degree in that leg is at least $2\alpha d$. These two high-vertex sets are disjoint. A common high vertex would lie in $W_{23}$ with both $U_1$-degrees high, or in $U_1$ with its $21$ in-degree and $13$ out-degree high. These possibilities would allow moves (ii) and (iii), respectively. Within each leg, source and target sets are disjoint, so each high vertex plays exactly one relevant role.
		
		\smallskip
		
		\textbf{Step 2: Handling matchings or high-degree vertices.}
		If $F_{23}$ contains a genuine matching of size $K$, then Lemma~\ref{lem:direct} applies directly. Otherwise, take a maximal matching $M$ with $|M| \le K$. Since the vertex set of a maximal matching necessarily covers all arcs of $F_{23}$, and every vertex has total degree less than $4\alpha d$ in $F_{23}$, it follows that $e(F_{23}) < 8K\alpha d$.
		From $e(F_{21})+e(F_{22})+e(F_{23})=d|S_2|$ and $e(F_{12})+e(F_{22})+e(F_{32})=d|T_2|$, we obtain $e(F_{21})+e(F_{23})-e(F_{12})-e(F_{32})=d|S_2|-d|T_2|=dh$. Similarly, from $e(F_{13})+e(F_{23})+e(F_{33})=d|T_3|$ and $e(F_{31})+e(F_{32})+e(F_{33})=d|S_3|$, it follows that $e(F_{13})+e(F_{23})-e(F_{31})-e(F_{32})=dh$. Hence $e(F_{13})\ge dh-e(F_{23})$ and $e(F_{21})\ge dh-e(F_{23})$. Recall that $e(F_{23})<8K\alpha d$. This implies that
		\begin{equation}\label{eq:legmass}
			e(F_{21}),\, e(F_{13}) \ge dh - e(F_{23}) > (h - 8K\alpha)d.
		\end{equation}
		
		We call a leg small if it contains no genuine matching of size $L$. A maximal matching in such a leg provides a vertex cover of size at most $2L$. Deleting all high vertices leaves at most $4L\alpha d$ arcs, because every remaining vertex in the cover has degree less than $2\alpha d$ into the relevant leg direction. If a small leg had at most $h-1$ high vertices, then its arc count would satisfy $e(F_{ij}) \le (h-1)d + 4L\alpha d$, contradicting \eqref{eq:legmass} since $(8K+4L)\alpha < 1$. Therefore every small leg contains at least $h$ high vertices.
		
		\smallskip
		
		\textbf{Step 3: The three matching alternatives.} We choose all high vertices to be moved before changing their coordinates simultaneously. These changes need not preserve $S_1=T_1$.
		If both legs are small, select $h$ high vertices in each leg. Since the high-vertex sets of the two legs are disjoint, all selected vertices are distinct. Changing a high-out role of type $ij$ replaces its row $i$ with $j$, while changing a high-in role replaces its column $j$ with $i$, either operation subtracts $\mathbf e_i - \mathbf e_j$ from the imbalance vector. Applying $h$ changes of type $21$ and $h$ changes of type $13$ together removes $(0,h,-h)$. Every affected directional degree was initially at least $2\alpha d$ and remains at least $\alpha d$ after the changes. We thus obtain a balanced partition of the original regular digraph satisfying $\operatorname{Rect}(\alpha,2\eta)$, so Theorem~\ref{thm:balanced} applies.
		
		Suppose only the $F_{21}$ leg is small. Select $h$ high vertices in this leg. Make the same changes for these vertices. The imbalance becomes $(h,0,-h)$. From a size $L$ matching in $F_{13}$, delete every arc incident with a changed vertex; at most $h$ arcs are removed, leaving at least $K$ arcs that retain their original type $13$. If the new support graph is connected, select two vertices that witness the arcs of a spanning tree in support graph, then choose $h$ of the remaining matching arcs avoiding these two vertices and contract precisely those arcs. This exactly eliminates the imbalance while preserving the tree witnesses, and Lemma~\ref{lem:completion} applies. If the new support graph is disconnected, condition~\eqref{eq:component} forces indices $1,3$ into one component while index $2$ is isolated, hence $S_2 = T_2$ forms a genuine original diagonal class. Relabeling indices and applying Lemma~\ref{lem:direct} to the retained size $K$ matching from the positive to the negative imbalance index completes the argument. The case where only the $F_{13}$ leg is small is symmetric: changing its $h$ roles yields imbalance $(-h,h,0)$, a size $K$ matching of type $21$ survives after removing arcs incident with changed vertices, and either Lemma~\ref{lem:completion} or Lemma~\ref{lem:direct} applies depending on connectivity of the support graph, with the isolated index being genuinely diagonal by~\eqref{eq:component} when disconnected.
		
		Finally, suppose neither leg is small. Since $|W_{23}| - |W_{32}| = h > 0$, select a vertex $w \in W_{23}$. Choose $h$ arcs from a size $L$ matching in $F_{21}$ that avoid $w$, and then choose $h$ arcs from a size $L$ matching in $F_{13}$ that avoid $w$ and all $2h$ previously used vertices; this is feasible because $L > 3h+2$. The union forms a genuine matching of $2h$ arcs. Contracting them precisely eliminates all imbalances. Each contraction in the first leg yields an off-diagonal entry meeting index $1$, while the untouched vertex $w$ supplies arc $23$, so the support graph is connected and Lemma~\ref{lem:completion} provides the Hamilton cycle.
	\end{proof}

	\begin{lemma}\label{lem:large}
		Let $D$ be a strongly well-connected $d$-regular digraph on $n\le 3d$ vertices that admits a partition satisfying $\operatorname{Rect}(\kappa,\eta)$ with $S_1=T_1=U$ and $(h_1,h_2,h_3)=(0,h,-h)$. If $h\ge\lceil100/\kappa\rceil$, then $D$ has a Hamilton cycle.
	\end{lemma}
	\begin{proof}
Take disjoint roots $rp,qs$ across $U$, with $p,q\in U$ and $r,s\notin U$, and define $\sigma=\mathbf1_{r\in S_2}-\mathbf1_{s\in T_2}$ together with $h'=h-\sigma\le h+1$. Since $|W_{23}|-|W_{32}|=h>2$, pick a vertex $w\in W_{23}\cup W_{32}$ distinct from $r$ and $s$. Form $F$ by deleting circulations as in the proof of \eqref{eq:acyclic}. Since the type digraph $T$ is acyclic and has imbalance $(0,h,-h)$, its nonempty types are contained in $\{21,13,23\}$. Indeed, every path in the decomposition preceding \eqref{eq:acyclic} goes from $2$ to $3$, directly or via $1$. Hence the arc counts satisfy $e(F_{21})=e(F_{13})$ and $e(F_{21})+e(F_{23})=dh$. Set $\xi=e(F_{21})/d=e(F_{13})/d$ and $\zeta=e(F_{23})/d$, so that $\xi+\zeta=h$. Recall that the resources of type $ij$ consist of: a high-out role $(v^+,j)$ for each $v\in X_{ij}^{+}$; a high-in role $(i,v^-)$ for each $v\in X_{ij}^{-}$; and each matching arc $uv\in M_{ij}$, represented by $(u^+,v^-)$. High-out and high-in roles receive weight $\max\{d_{F_{ij}}^{\pm}(v)/d,\beta\}$, while matching resources receive weight $\beta$. Multiply all resource weights by $\rho=1+\kappa/4$. For sufficiently small $\eta$, we have $4\beta\le\kappa/4$, and $\rho(1-\kappa+4\beta)\le(1+\kappa/4)(1-3\kappa/4)< 1$. Thus every directional weight remains less than one. Delete every resource using either directional symbol of any of the five vertices $p,q,r,s,w$ fixed earlier in the proof. The total deleted weight is less than ten. Writing $w_{ij}$ for the remaining type weights, set $\Omega=\max\{\rho\xi-w_{21},0\}+\max\{\rho\xi-w_{13},0\}+\max\{\rho\zeta-w_{23},0\}$. Recall that $\ell(v^{\pm})\le\frac{b_D^{\pm}(v)}d+4\beta\le1-\kappa+4\beta< 1$. The total resource weight $w_{ij}^{0}$ of each type satisfies $w_{ij}^{0}\ge\frac{e(F_{ij})}d-C\theta$, then $\Omega< 10+3\rho C\theta< 11$. Let $\xi_0=\min\{\rho\xi,w_{21},w_{13}\}$ and $\zeta_0=\min\{\rho\zeta,w_{23}\}$. Then $\xi_0+\zeta_0\ge\rho(\xi+\zeta)-\Omega>\rho h-11>h+1\ge h'$, where $h\ge\lceil100/\kappa\rceil$ gives $\kappa h/4\ge25$.

Choose $0\le \xi_1\le \xi_0$ and $0\le \zeta_1\le \zeta_0$ with $\xi_1+\zeta_1=h'$. Apply Lemma~\ref{lem:round} with targets $l_{21}=l_{13}=\xi_1$, $l_{23}=\zeta_1$ and all other targets zero. These targets vanish on absent types even if $\xi=0$ or $\zeta=0$. The target imbalance is $(0,h',-h')$, and its deficit is zero. It yields at most $2h'$ resources. realize them using Lemma~\ref{lem:realization}, with $p,q,r,s,w$ forbidden as new endpoints. Its size hypothesis holds because $h'\le h+1\le2\eta n+1$ and, for sufficiently small $\eta$ and sufficiently large $n$, $\theta d\ge\eta^{1/3}n/3>4h'+7$. The resulting path system avoids these five vertices and has the required imbalance $(0,h',-h')$. Adjoining the two disjoint roots adds two arcs and gives divergence $(0,\sigma,-\sigma)$. Thus the union is balanced and consists of at most $2h'+2\le2h+4\le 5\eta n$ arcs, for sufficiently large $n$. The roots create an arc incident with index $1$, while the untouched vertex $w$ supplies the edge $23$. Hence the contracted support graph is connected, and Lemma~\ref{lem:completion} applies.
\end{proof}
	
	For a strongly well-connected $d$-regular digraph that admits a partition satisfying $\operatorname{Rect}(\kappa,\eta)$ and has some genuinely diagonal index, we may assume without loss of generality that the diagonal index is $1$. Set $H_0 = \lceil 100/\kappa \rceil$ and select the constants $K$, $L$, and $\alpha$ from Lemma~\ref{lem:bounded} before choosing $\eta$. Then $h_1 = 0$ and $h_2 = -h_3$. If $h_2 = 0$, Theorem~\ref{thm:balanced} directly yields a Hamilton cycle. Otherwise, interchanging indices $2$ and $3$ allows us to assume $h_2 = h > 0$. Lemma~\ref{lem:bounded} applies when $h \le H_0$, while Lemma~\ref{lem:large} applies when $h > H_0$. Since the degree constant remains the fixed $\alpha$ after the bounded coordinate change, this order of choices meets all requirements, and we obtain the following theorem.
	\begin{lemma}\label{lem:diagonal}
		Let $0<1/n\ll\eta\ll\kappa\le1/4$. A strongly well-connected $d$-regular digraph on $n\le 3d$ vertices that admits a partition satisfying $\operatorname{Rect}(\kappa,\eta)$ is Hamiltonian, provided some index is genuinely diagonal.
	\end{lemma}
	
	\subsection{Proof of Theorem \ref{thm:partial}}\label{sec:partialrectangles}
	
	\begin{proof}
		Let $\delta=1/100$ and $\kappa_0=\delta/4$. Choose $\eta$ sufficiently small for Lemma~\ref{lem:diagonal} with degree constant $\kappa_0$ and error $3\eta$, and for all resource estimates below. In particular, setting $\theta=(3\eta)^{1/3}$ and $\beta=54\theta$, we require $3\eta\le\delta$, $\beta\le\kappa_0/4$ and $3C\theta+20\delta+30\beta+20\eta<1$. The \emph{typical support graph} is defined on $V(D)\setminus \mathrm{Ex}$, with an arc $ij$ present whenever a typical vertex has coordinates $ij$ or $ji$; these coordinates remain fixed throughout the proof. Each partial row and column only acquires vertices from $\mathrm{Ex}$, so every completed class has size between $d-\eta n$ and $d+2\eta n$. Moreover, the partial out-degrees into the corresponding partial columns and the partial in-degrees from the corresponding partial rows are already at least $d-\eta n$, and can only increase as the partition is completed. Every assignment described below gives each exceptional vertex at least $\delta d/2$ neighbours in each assigned direction. Since $\kappa_0=\delta/4$, every completed partition satisfies $\operatorname{Rect}(\kappa_0,3\eta)$ with the original exceptional set $\mathrm{Ex}$.
		
		\smallskip
		
		\textbf{Case 1: the typical support graph is connected.}
		Choose two typical vertices that witness a spanning tree (in support graph). Assign each $v\in \mathrm{Ex}$ to a row maximizing $d_D^+(v,T_i^0)$ and a column maximizing $d_D^-(v,S_j^0)$. Each of these chosen degrees is at least $(d-|\mathrm{Ex}|)/3\ge d/4$. Fully protect the two chosen typical vertices. Their total cost is at most $12\eta+16\beta$, so Lemma~\ref{lem:protected} applies and yields a balanced path system with at most $2H$ arcs that retains the tree. Since $H\le6\eta n$ in the full $\operatorname{Rect}(\kappa_0,3\eta)$ partition, we have $2H\le12\eta n<10(3\eta)n$. Lemma~\ref{lem:completion} then provides the Hamilton cycle.
		
		\smallskip
		
		\textbf{Case 2: the typical support graph has two components.}
		One index is isolated; rename it $1$, so that $U_1 = S_1^0 = T_1^0$. Define $W = (V(D) \setminus \mathrm{Ex}) \setminus U_1$, and choose a typical vertex $w$ that witnesses the support graph arc $23$. For any $v \in \mathrm{Ex}$, if both $d_D^+(v, U_1)$ and $d_D^-(v, U_1)$ are at least $\delta d$, then $v$ can be assigned to the diagonal class $11$. If both $d_D^+(v, W)$ and $d_D^-(v, W)$ are at least $\delta d$, then $v$ can be assigned a row and a column from $\{2,3\}$, each chosen to maximize the corresponding partial directional degree; consequently, each such degree is at least $\delta d/2$.
		
		If every exceptional vertex admits at least one of these two options, assign one such option to each. The resulting full partition satisfies $S_1 = T_1$ in the original digraph, and Lemma~\ref{lem:diagonal} completes the argument. Otherwise, select an exceptional vertex $v$ that admits neither option. Because $d_D^\pm(v, U_1) + d_D^\pm(v, W) \ge d - |\mathrm{Ex}|$, the failures cannot occur in the same direction. Hence one of the following holds: $d_D^+(v, U_1) \ge d - |\mathrm{Ex}| - \delta d, d_D^-(v, U_1) < \delta d \text{\ or\ }d_D^-(v, U_1) \ge d - |\mathrm{Ex}| - \delta d, \quad d_D^+(v, U_1) < \delta d.$
		In the first case, assign $v$ row $1$ and an outside column with maximal partial in-degree; in the second case, assign it column $1$ and an outside row with maximal partial out-degree. All other exceptional vertices are assigned using one of their available options, or by the same directional rule if neither option exists. In the first case the full partition yields $\frac{b_D^+(v) + d_D^-(v, S_1)}{d} \le 2\delta + 2|\mathrm{Ex}|/d \le 4\delta$; the second case obeys the symmetric bound. Half-protect $v$ at index $1$ and fully protect the typical vertex $w$. The total cost is at most $4\delta + 6\beta + 6\eta + 8\beta$, which stays within the allotted budget. Index $1$ is isolated in the typical support graph, so half-protection applies. After balancing, an arc incident with $1$ together with the fixed arc $23$ survives, and the construction is complete.
		
		\smallskip
		
		\textbf{Case 3: the typical support graph has no arcs.}
		Now set $U_i = S_i^0 = T_i^0$ for each $i$. For every $v \in \mathrm{Ex}$, define $O(v) = \{ i : d_D^+(v, U_i) \ge \delta d \}$ and $I(v) = \{ i : d_D^-(v, U_i) \ge \delta d \}$. Note that both sets are nonempty, suppose $O(v) = \emptyset$. Then $d_D^+(v)<3\delta d+|\mathrm{Ex}|<d$, a contradiction. The argument for $I(v)$ is symmetric. If $O(v) \cap I(v) \neq \emptyset$, assign $v$ diagonally at a common index. Otherwise, these two nonempty subsets of the three-element index set are disjoint, so at least one is a singleton. Select an index $D(v)$ from a singleton direction and call it the dominant index of $v$. When both are singletons, either direction may be chosen. The corresponding degree to $U_{D(v)}$ is then at least $d - |\mathrm{Ex}| - 2\delta d$. Let $J(v)$ be the nonempty set in the other direction, necessarily contained in the remaining two indices. Choosing any $j \in J(v)$ assigns $v$ to the ordered pair $D(v)j$ if the dominant direction is outgoing, or to $jD(v)$ if it is incoming.
		
For each $v\in\mathrm{Ex}$ with $O(v)\cap I(v)=\varnothing$, we can half-protect $v$ at its dominant index at cost at most $5\delta+6\beta$. Indeed, its dominant bad degree is at most $|\mathrm{Ex}|+2\delta d$, and its degree in the opposite direction to the corresponding full row or column is at most $|\mathrm{Ex}|+\delta d$. All three indices are isolated in the typical support graph. If $J(v)$ is a singleton, the degree in the other direction is at least $d-|\mathrm{Ex}|-2\delta d$, allowing full protection at cost at most $6\delta + 8\beta$. Let $\mathcal{D}$ be the set of dominant indices of exceptional vertices whose two sets are disjoint. Relabel the indices so that, when $\mathcal D$ is nonempty, $\mathcal D=\{1,\ldots,|\mathcal D|\}$. In each of the following cases, complete all unspecified assignments according to the rules above before applying any lemma.

If $\mathcal{D}=\emptyset$, assign all diagonally and apply Theorem~\ref{thm:balanced}. If $\mathcal{D}=\{1\}$, then if every $J(v)$ contains $2$ we choose weak index $2$ throughout leaving index $3$ diagonal, while if every $J(v)$ contains $3$ we choose weak index $3$ throughout leaving index $2$ diagonal, both covered by Lemma~\ref{lem:diagonal}; otherwise there exist distinct vertices with $J(v)=\{3\}$ and $J(w)=\{2\}$, which we fully protect retaining arcs $13$ and $12$ at cost at most $12\delta+16\beta$, then apply protected balancing and completion. If $\mathcal{D}=\{1,2\}$, then when some vertex dominant at $1$ has $2\notin J(v)$, we get $J(v)=\{3\}$; fully protect it, retaining arc $13$, and half-protect a vertex dominant at $2$, at cost at most $11\delta+14\beta$, where arc $13$ plus non-isolation at index $2$ gives a connected support graph, and the symmetric case for dominant index $2$ is identical. Otherwise every vertex dominant at $1$ admits weak index $2$ and every vertex dominant at $2$ admits weak index $1$, so choosing these places all cross vertices in indices $1,2$, leaving index $3$ genuinely diagonal and invoking Lemma~\ref{lem:diagonal}. If $\mathcal{D}=[3]$, pick one vertex per dominant index and half-protect the three at cost at most $15\delta+18\beta$; after balancing every index is non-isolated, so the support graph is connected and Lemma~\ref{lem:completion} applies. In every protective case the total cost plus $3C\theta$ is strictly less than one by the initial choice, and the realized systems contain at most $2H$ arcs, within the completion bound.
	\end{proof}
	
	\section{Concluding Remarks}\label{sec:concluding}
	
	Let $D$ be a digraph and let $k$ be a positive integer. We say that $D$ is strongly $k$-connected if $D-S$ is strongly connected for every set $S\subseteq V(D)$ with $|S|\le k-1$. It is natural to ask whether the degree threshold can be further lowered for strongly $3$-connected digraphs.
	
	\begin{question}
		Does every strongly $3$-connected $d$-regular digraph on $n$ vertices with $n$ sufficiently large and $d\geq n/4$ contain a Hamilton cycle?
	\end{question}
	
	If the answer is affirmative, the degree threshold in this question is best possible, as noted in~\cite{LPY2024}. It is also interesting to determine the smallest constant $c_k$ such that every sufficiently large $k$-strong $d$-regular digraph on $n$ vertices with $d\geq c_k n$ contains a Hamilton cycle.
	
	\bigskip
	
	\section*{Declaration on the Use of Generative AI.}
	
	In the preparation of this paper, AI (GPT) tools were employed to assist with proof and to polish the writing.  All AI-assisted content was carefully reviewed, verified, and revised by the authors, who take full responsibility for the accuracy, integrity, and originality of the work presented herein.
		
\end{document}